\documentclass[hidelinks,onefignum,onetabnum]{siamart251216}

\usepackage{graphicx}
\usepackage[caption=false]{subfig}
\usepackage{multirow}
\usepackage{amssymb,amsfonts}
\usepackage[mathscr]{euscript}
\usepackage{textcomp}
\usepackage{manyfoot}
\usepackage{booktabs}
\usepackage{algorithmicx}
\usepackage{algpseudocode}
\usepackage{listings}

\newsiamthm{claim}{Claim}
\newsiamremark{rem}{Remark}
\newsiamremark{assume}{Assumption}

\title{Full Description of Benjamin--Feir Instability of
	Small-Amplitude Periodic Traveling Waves for a
	Cubic Generalized Camassa--Holm Equation}
	
\author{
    Shiying Wu\thanks{School of Mathematics,
	Guangxi University, Nanning 530004, P. R. China
}
\and
Xiaokai He\thanks{School of Mathematics and Statistics,
	Hunan First Normal University,
	Changsha 410205, P. R. China
}
\and
Aiyong Chen\thanks{Corresponding author.
	School of Mathematics and Statistics,
	Hunan First Normal University,
	Changsha 410205, P. R. China
	(\email{aiyongchen@163.com}).
}
}

\DeclareRobustCommand{\cgCH}{cgCH}
\headers{Benjamin--Feir Instability for \cgCH}
        {Shiying Wu, Xiaokai He, and Aiyong Chen}

\ifpdf
\hypersetup{
	pdftitle={Full Description of Benjamin--Feir Instability of
		Small-Amplitude Periodic Traveling Waves for a
		Cubic Generalized Camassa--Holm Equation},
	pdfauthor={Shiying Wu, Xiaokai He, and Aiyong Chen}
}
\fi

\begin{document}
	
	\maketitle
	
	\begin{abstract}
		We consider a cubic generalized Camassa--Holm equation and analyze Benjamin--Feir instability of smooth, small-amplitude periodic traveling wave solutions. More exactly, we establish the complete splitting of the three eigenvalues of the linearized operator near the origin associated with such solutions. The analysis employs a recently developed method introduced by Berti et al., which combines the Bloch–Floquet decomposition with a symplectic version of Kato’s perturbation theory. In the unstable regime, the two spectral branches bifurcating from the origin meet again at two nonzero points on the imaginary axis and form a figure-eight structure. In the stable regime, all three eigenvalues near zero remain purely imaginary. These results refine the instability criterion by describing the local spectral geometry away from degenerate parameter values.
	\end{abstract}
	
	
	
	\section{Introduction}
	The generalized Camassa--Holm equation 
	\begin{equation}\label{gCH}
		u_{t}-u_{txx}+\left(\frac{p}{2}u^{p-1}\left(u^{2}-u_{x}^{2}\right)+u^{p}\left(u-u_{xx}\right)\right)_{x}=0, \quad p\in\mathbb{Z}^{+}
	\end{equation}
	was proposed as a model for nonlinear water waves independently by Hakkaev and Kirchev\cite{HK2005} and Anco et al.\cite{ARGB2015}. It provides a mathematical framework for investigating the stability and dynamical behavior of nonlinear dispersive waves\cite{HK2006,LZL2013,Zhang2022}. Traveling wave solutions play an important role in the study of nonlinear partial differential equations, providing insights into wave propagation and stability. In particular, solitary waves and periodic traveling waves have attracted considerable attention.
	
	The instability of periodic waves under long-wave perturbations is a fundamental problem in fluid mechanics. If the spectrum of the linearized operator associated with the linearization about a traveling wave solution near the origin intersects the open, right half-plane of $\mathbb{C}$, the traveling wave is called modulationally unstable. Modulational instability, also known as Benjamin--Feir instability, was first investigated for Stokes waves by Benjamin and Feir\cite{BF1967}. Lighthill\cite{Lighthill1965} and Zakharov\cite{Zakharov1967} also obtained related results. This phenomenon has been supported by numerical computations\cite{McLean1982,DO2011,KDZ2016,CDT2022,CD2023}. The first rigorous proof of Benjamin--Feir instability was established by Bridges and Mielke\cite{BM1995} in the finite-depth case and by Nguyen and Strauss\cite{NS2023} in the infinite-depth case. Both Bridges and Mielke\cite{BM1995} and Nguyen and Strauss\cite{NS2023} reduced the spectral problem to a $4\times 4$ matrix and established the existence of eigenvalues with nonzero real parts. Alternative approaches based on the periodic Evans function\cite{HY2023} and variational structure\cite{BH2014} have also been developed. More recently, Berti, Maspero and Ventura\cite{BMV2022} provided a complete description of the unstable spectrum near the origin for deep-water Stokes waves, showing that it exhibits a figure-eight structure, and subsequently extended their analysis to the finite-depth and critical-depth cases\cite{BMV2023,BMV2024}. Related stability results for capillary-gravity waves can be found in \cite{HM2025,SW2025}.
	
	Modulational instability has also been studied for various nonlinear dispersive equations, including the Camassa--Holm equation by Johnson and Oregero\cite{JO2025}, the Novikov equation by Ehrman, Johnson and Lafortune\cite{EJL2025}, the $b$-family equation by Fan, Wang and Xu\cite{FWX2025}, the $b$-family of Novikov equation by Zhao, Lu, and Chen\cite{ZLC2026}, generalized KdV equations by Bronski and Johnson\cite{BJ2010}, nonlinear Schr\"odinger-type equations by Gallay and Haragus\cite{GH2007} and Leisman, Bronski, Johnson and Marangell\cite{LBJM2021}, fractional KdV-type equations by Johnson\cite{Johnson2013}, the Whitham equation by Hur and Johnson\cite{HJ2015}, the full-dispersion Camassa--Holm equation by Hur and Pandey\cite{HP2017}, and the Ostrovsky equation by Bhavna, Johnson and Pandey\cite{BJP2024}. The figure-eight structure of the unstable spectrum near the origin has also been established for generalized Korteweg--de Vries equations by Maspero and Radakovic\cite{MR2025}. More recently, Fan, Gao and Li\cite{FGL2026} applied the spectral reduction method of Berti, Maspero and Ventura\cite{BMV2022} to the modified Camassa--Holm equation and proved modulational stability of small-amplitude periodic traveling waves with $k>0$.
	
	In our previous work\cite{WCHmanuscript}, we studied modulational instability of the cubic generalized Camassa--Holm (cgCH) equation
	\begin{equation}\label{p=2}
		u_{t}-u_{txx}+\left(u\left(u^{2}-u_{x}^{2}\right)+u^{2}\left(u-u_{xx}\right)\right)_{x}=0,
	\end{equation}
	which is the $p=2$ case of \eqref{gCH}. We proved that, for $k>0, k\neq 2$, sufficiently small, $2\pi/k$-periodic traveling waves of \eqref{p=2} are modulationally unstable if  $h(k)<0$ and modulationally stable if $h(k)>0$, where $h(k):=-(3-k^{2})(k^8+k^6-23k^{4}-39k^{2}-36)$. Moreover, for $k^{2}<3$, the waves are spectrally stable. However, our previous study established modulational instability near the origin without describing the geometry of the unstable spectral branches. In this paper, we provide a full description of the spectrum near zero of the linearized operator associated with smooth small-applitude periodic traveling wave solutions.
	
	Taking the traveling wave transformation $u(x,t)=\varphi(x-ct)$, where $c>0$ is the wave speed, the cgCH equation \eqref{p=2} becomes
	\begin{equation}\label{traveling.wave.eq}
		-\left(c\varphi'-c\varphi'''\right)+\left(2\varphi^{3}-\varphi(\varphi')^{2}-\varphi^{2}\varphi''\right)'=0.
	\end{equation}
	Integrating \eqref{traveling.wave.eq} once, we obtain
	\begin{equation}\label{traveling.wave.integral.eq}
		c\varphi-c\varphi''-\left(2\varphi^{3}-\varphi(\varphi')^{2}-\varphi^{2}\varphi''\right)=g,
	\end{equation}
	where $g\in\mathbb{R}$ is a constant of integration.
	
\begin{figure}[htbp]
		\centering
		\subfloat[]{%
			\label{fig.phase}
			\includegraphics[width=0.48\textwidth]{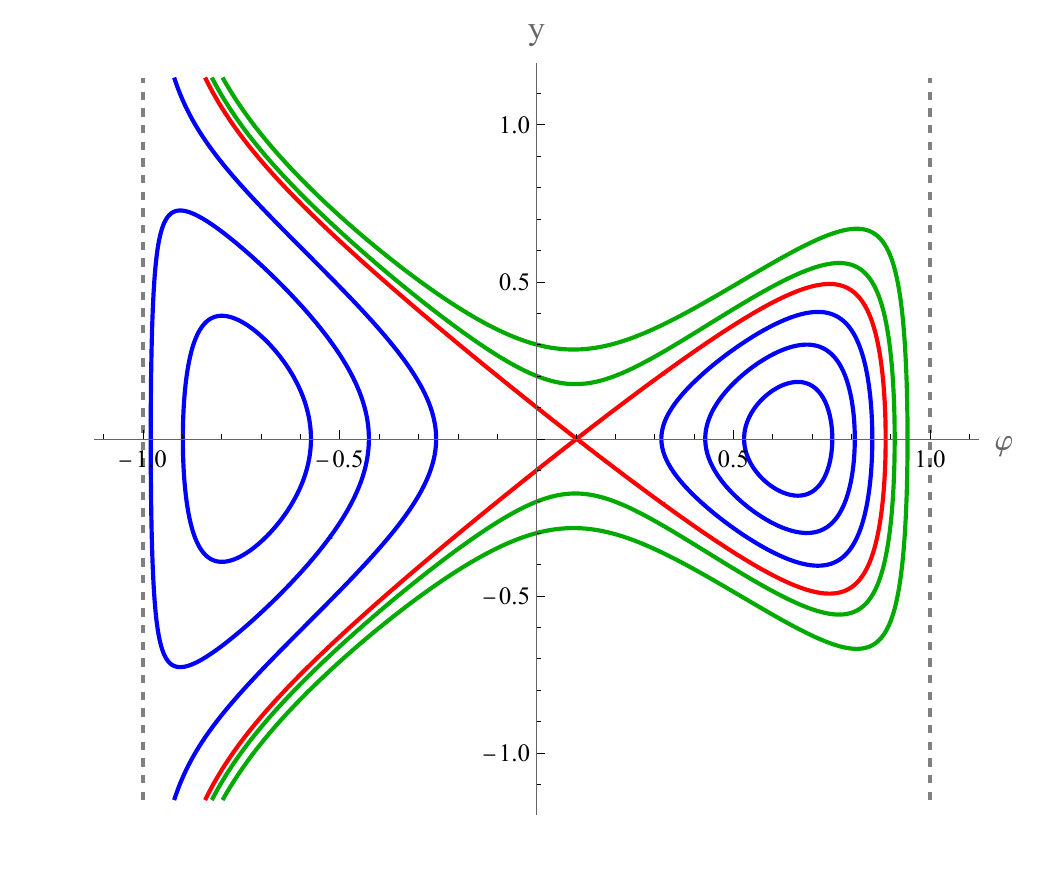}
		}
		\subfloat[]{%
		    \label{gif:potential}
		    \includegraphics[width=0.48\textwidth]{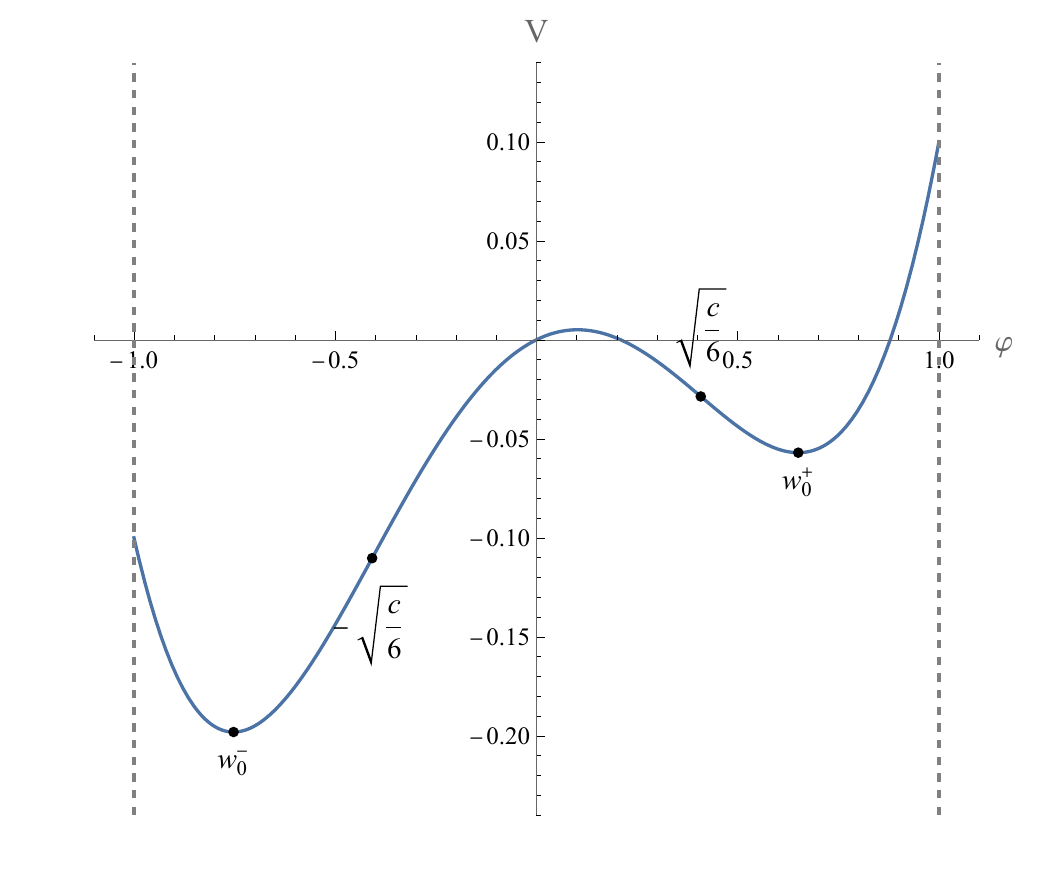}
		}
		\caption{(a) The phase portrait determined by \eqref{first.integral}, where $y=\varphi'$.
			(b) The effective potential function $V(\varphi)$.}
		\label{fig:phase-potential}
	\end{figure}

	According to the elementary theory of ordinary differential equations, if $\varphi^{2}(x)<c$ or $\varphi^{2}(x)>c$ holds for all $x\in\mathbb{R}$, then $\varphi\in C^{\infty}(\mathbb{R})$. In this paper, we restrict our attention to traveling wave solutions satisfying
	\begin{equation}\label{smooth.condition}
		\varphi^{2}(x)<c \quad \text{for all}\, x\in\mathbb{R}.
	\end{equation}
	Multiplying \eqref{traveling.wave.integral.eq} by $\varphi'$ and integrating, we obtain the quadrature representation
	\begin{equation}\label{first.integral}
		\frac12(c-\varphi^{2})(\varphi')^{2}=E-\frac12\varphi^{4}+\frac{c}{2}\varphi^{2}-g\varphi,
	\end{equation}
	where $E\in\mathbb{R}$ is another constant of integration. The phase portrait determined by \eqref{first.integral} is shown in Fig.\ref{fig:phase-potential}(a).
	
	According to elementary phase plane analysis, as long as the effective potential function
	\begin{equation}
		V(\varphi;g,c)=\frac12\varphi^{4}-\frac{c}{2}\varphi^{2}+g\varphi
	\end{equation}
	possesses a non-degenerate strict local minimum within the interval $\varphi\in(-\sqrt{c},\sqrt{c})$, \eqref{traveling.wave.integral.eq} possesses a family of smooth periodic solutions satisfying \eqref{smooth.condition}. In fact,
	\[
	V'(\varphi;g,c)=2\varphi^{3}-c\varphi+g,
	\]
	where the prime denotes differentiation with respect to $\varphi$. By direct calculation, we obtain
	\begin{equation}
		\begin{aligned}
			V(0;g,c)&=0,\qquad V'(0;g,c)=g,\\
			V(-\sqrt{c};g,c)&=-g\sqrt{c},\qquad V(\sqrt{c};g,c)=g\sqrt{c}.
		\end{aligned}
	\end{equation}
	Moreover, since
	\[
	V''(\varphi;g,c)=6\varphi^{2}-c,
	\]
	the inflection points of $V$ are determined by the equation
	\[
	V''(\varphi;g,c)=0,
	\]
	which yields
	\[
	\varphi=\pm\sqrt{\frac{c}{6}}.
	\]
	Consequently, we have
	\begin{equation}
		V''(\varphi;g,c)<0 \quad\text{for all}\, |\varphi|<\sqrt{\frac{c}{6}},
	\end{equation}
	and
	\begin{equation}
		V''(\varphi;g,c)>0 \quad\text{for all}\, \sqrt{\frac{c}{6}}<|\varphi|<\sqrt{c}.
	\end{equation}
	When $c>3(g^{2}/2)^{1/3}$, we have
	\begin{equation}
		\begin{aligned}
			V'\left(-\sqrt{\frac{c}{6}};g,c\right)&=g+\frac{2c}{3}\sqrt{\frac{c}{6}}>0,\\
			V'\left(\sqrt{\frac{c}{6}};g,c\right)&=g-\frac{2c}{3}\sqrt{\frac{c}{6}}<0.
		\end{aligned}
	\end{equation}
	In addition, under the same condition,
	\begin{equation}
		\begin{aligned}
			V'(-\sqrt{c};g,c)&=g-c^{3/2}<0,\\
			V'(\sqrt{c};g,c)&=g+c^{3/2}>0.
		\end{aligned}
	\end{equation}
	Therefore, the effective potential function possesses two non-degenerate strict local minima at certain points
	\[
	w_{0}^{-}\in\left(-\sqrt{c},-\sqrt{\frac{c}{6}}\right)
	\]
	and
	\[
	w_{0}^{+}\in\left(\sqrt{\frac{c}{6}},\sqrt{c}\right),
	\]
	respectively. By elementary phase plane analysis, we can conclude that for each $g\in\mathbb{R}$ and $c>3(g^{2}/2)^{1/3}$, there exist two families of periodic solutions of \eqref{traveling.wave.integral.eq} that oscillate around the equilibrium solutions $w_{0}^{-}$ and $w_{0}^{+}$, respectively. The schematic diagram of the function $V(\varphi;g,c)$ is shown in Fig.\ref{fig:phase-potential}(b).
	
	For the subsequent spectral stability analysis, we now give a more precise description of these periodic traveling waves in the small-amplitude regime. In our previous work \cite{WCHmanuscript}, we constructed such waves by introducing the wave number $k$ and the amplitude parameter $a$. More precisely, for $k>0$, $k\neq 2$, and $g>0$, these solutions take the form
	\[
	u(x,t)=w(k(x-ct);a,g,k),
	\]
	where $|a|$ is sufficiently small and $w$ is even and $2\pi$-periodic. The wave profile and speed, in the moving coordinate $z=k(x-ct)$, admit the expansions
	\begin{equation}
		\begin{aligned}
			w(z;a,g,k)
			&=w_{0}+a\cos z+a^{2}(p_{1}+p_{2}\cos(2z))+O(a^{3}),\\
			c(k,a,g)&=c_{0}+a^{2}c_{2}+O(a^{4}),
		\end{aligned}
	\end{equation}
	where
	\begin{equation}\label{w0.c0}
		w_{0}(k,g)=-g^{\frac{1}{3}}\left(\frac{k^{2}-4}{k^{2}+1}\right)^{-\frac{1}{3}},\quad c_{0}(k,g)=g^{\frac{2}{3}}\left(\frac{k^{2}-4}{k^{2}+1}\right)^{-\frac{2}{3}}\left(\frac{k^{2}+6}{k^{2}+1}\right),
	\end{equation}
	and
	\begin{equation}\label{p1.zw}
		p_{1}=-\frac{2k^{6}+15k^{4}-9k^{2}-12}{30k^{2}\left(k^{2}-4\right)w_{0}},
	\end{equation}
	\begin{equation}\label{p2.zw}
		p_{2}=\frac{\left(k^{2}+2\right)(k^{2}+1)}{10k^{2}w_{0}},
	\end{equation}
	\begin{equation}\label{c2.zw}
		c_{2}=\frac{k^{6}-6k^{4}-57k^{2}-60}{6\left(k^{2}-4\right)(k^{2}+1)}.
	\end{equation}
	
	Note that, for $g>0$, the ranges $0<k<2$ and $k>2$ correspond to the periodic traveling waves bifurcating from the equilibrium solutions $w_{0}^{+}$ and $w_{0}^{-}$, respectively.
	
	To investigate the spectral stability of these periodic traveling waves, we recall that for the perturbation $w \mapsto w+\epsilon V(z,t)$, performing linearization of the cgCH equation \eqref{p=2} yields
	\[
	V_t=\mathcal J\mathcal L_{a} V,
	\]
	with $\mathcal J=k\partial_{z}(1-k^{2}\partial_{z}^{2})^{-1}$ and
	\[
	\mathcal L_{a}:=-k^{2}\partial_{z}\left(\left(c-w^{2}\right)\partial_{z}\right)+c-6w^{2}+k^{2}w_{z}^{2}+2k^{2}ww_{zz}.
	\]
	Taking $V(z,t)=e^{\lambda t}v(z), \lambda\in \mathbb C$, we have the spectral problem
	\begin{equation}\label{def.A_a}
		\lambda v=\mathcal J\mathcal L_{a} v=:\mathcal A_{a} v,
	\end{equation}
	where the operator $\mathcal A_{a}$ is defined on $L^{2}(\mathbb{R})$. Since $w$ is real-valued and even, the spectrum of $\mathcal A_{a}$ is symmetric with respect to both the real and imaginary axes. Then spectral stability amounts to the spectrum being entirely contained in the imaginary axis. Since $\mathcal A_{a}$ has $2\pi$-periodic coefficients, Bloch--Floquet theory gives
	\begin{equation}\label{Bloch.operator}
		\sigma_{L^{2}(\mathbb R)}(\mathcal A_{a})
		=
		\bigcup_{\xi\in(-1/2,1/2]}
		\sigma_{L^{2}(\mathbb T)}(\mathcal A_{\xi,a}),
		\quad
		\mathcal A_{\xi,a}
		:=
		e^{-i\xi z}\mathcal A_{a} e^{i\xi z},
	\end{equation}
	where $\mathcal A_{\xi,a}$ is an unbounded operator on $L^{2}(\mathbb T)$.
	
	Although the spectral approach employed in this paper builds on the works of Berti, Maspero and Ventura \cite{BMV2022} and Maspero and Radakovic \cite{MR2025}, its application to the cgCH equation requires further analysis. Unlike the generalized KdV equations considered in \cite{MR2025}, the cgCH equation involves cubic nonlinearities coupled with higher-order spatial derivatives and a nonlocal structure arising from the inverse of $(1-\partial_{x}^{2})$. These features lead to a substantially different linearized operator.
	
	The cgCH equation also differs from the full-dispersion Camassa--Holm (FDCH) equation investigated by Hur and Pandey \cite{HP2017}, which incorporates the exact linear dispersion relation of water waves and allows for the effects of surface tension. While Hur and Pandey \cite{HP2017} established a modulational instability criterion for the FDCH equation, the geometry of its unstable spectrum was not determined. Moreover, the natural factorization of the FDCH linearized operator into a skew-adjoint operator and a second factor does not generally yield a self-adjoint second factor, preventing a direct application of the symplectic version of Kato's similarity transformation developed in \cite{BMV2022}.
	
	More closely related to the present work is the recent study of Fan, Gao and Li \cite{FGL2026} on the modified Camassa--Holm (mCH) equation, where an analogous spectral reduction was carried out to accommodate its nonlocal and nonlinear dispersive structures. Despite the structural similarities between the two equations, their modulational spectra exhibit markedly different behavior. While small-amplitude periodic traveling waves of the mCH equation are modulationally stable, those of the cgCH equation exhibit modulational instability in a bounded range of wave numbers. To characterize the resulting unstable spectrum, we compute the entries of the reduced Hamiltonian and reversible matrix and perform an exact block-diagonalization, keeping track of the terms governing the collision of eigenvalues on the imaginary axis. This enables us to go beyond the instability criterion established in \cite{WCHmanuscript} and obtain a complete description of the spectrum near the origin.
	
	For nonnegative integers $m_{j},n_{j}$, the notation $\mathcal O(\xi^{m_{1}}a^{n_{1}},\ldots,\xi^{m_{p}}a^{n_{p}})$ represents an analytic function of $(\xi,a)$ with values in a Banach space $X$ and satisfying
	\[
	\bigl\|\mathcal O(\xi^{m_{1}}a^{n_{1}},\ldots,\xi^{m_{p}}a^{n_{p}})\bigr\|_X
	\le C\sum_{j=1}^{p}|\xi|^{m_{j}}|a|^{n_{j}}
	\]
	in a neighborhood of $(0,0)$, for some constant $C>0$. We use $r(\xi^{m_{1}}a^{n_{1}},\ldots,\xi^{m_{p}}a^{n_{p}})$ to denote real-valued, real-analytic scalar remainder functions satisfying the same estimate. When several such remainder functions occur in the same formula, they are distinguished by subscripts, as $r_{j}$, $\hat r_{j}$ or $r_{j}'$.
	
	We are now in a position to state our main result.
	
	\begin{thm}\label{main.thm}
		Denote
		\begin{equation}\label{e_{w}}
			\mathrm{e}_{w}:=\frac{k^{8}+k^{6}-23k^{4}-39k^{2}-36}{5k^{2}(3+k^{2})},
		\end{equation}
		and
		\begin{equation}\label{e_{b}}
			\mathrm{e}_{b}:=\frac{5k^{2}(3-k^{2})}{(k^{2}+1)^{3}}w_{0}^{2}.
		\end{equation}
		Set $\mathrm{e}_{\mathrm{WB}}:=\dfrac{\mathrm{e}_{w}\mathrm{e}_{b}}{k^{2}+1}$.
		For $k>0, k\neq 2, k^{2}\neq 3$, there exist constants $a_{1}, \xi_{1}>0$ such that the following holds true:
		\begin{itemize}
			\item[(i)] If $\mathrm{e}_{\mathrm{WB}}>0$, there exists an analytic function $\underline{\xi}:[0,a_{1}) \to [0,\xi_{1})$ of the form
			\[
			\underline{\xi}(a)=\sqrt{\frac{\mathrm{e}_{\mathrm{WB}}}{\mathrm{e}_{b}^{2}}}(a+r(a^{2}))
			\]
			such that, for any $a\in[0,a_{1})$, the spectrum of $\mathcal A_{\xi,a}$ near zero consists of the purely imaginary eigenvalue
			\begin{equation}
				\lambda_{0}(\xi,a)=-ik\xi\frac{5k^{2}}{1+k^{2}}w_{0}^{2}+ik\xi r(a^{2},\xi^{2})
			\end{equation}
			and two eigenvalues $\lambda_{1}^{\pm}(\xi,a)$ of the form
			\begin{equation}\label{lambda_1^pm}
				\lambda_{1}^{\pm}(\xi,a)=
				\begin{cases}
					2ik\xi\left(\frac{5k^{2}}{(1+k^{2})^{2}}w_{0}^{2}+r(a^{2},\xi a,\xi^{2})\right)\pm k\xi\sqrt{\Delta_{\mathrm{BF}}}, \, & \xi\in[0,\underline{\xi}(a))\\
					2ik\xi\left(\frac{5k^{2}}{(1+k^{2})^{2}}w_{0}^{2}+r(a^{2})\right), \, & \xi=\underline{\xi}(a)\\
					2ik\xi\left(\frac{5k^{2}}{(1+k^{2})^{2}}w_{0}^{2}+r(a^{2},\xi a,\xi^{2})\right)\pm ik\xi\sqrt{\vert\Delta_{\mathrm{BF}}\vert}, \, & \xi\in(\underline{\xi}(a),\xi_{1})
				\end{cases}
			\end{equation}
			with
			\begin{equation}\label{bf.discriminant}
				\Delta_{\mathrm{BF}}(\xi,a):=\mathrm{e}_{\mathrm{WB}}a^{2}(1+\hat{r}_{1}(\xi,a))-\mathrm{e}_{b}^{2}\xi^{2}(1+\hat{r}_{2}(\xi,a)).
			\end{equation}
			The function $\underline{\xi}(a)$ is implicitly defined by $\Delta_{\mathrm{BF}}(\underline{\xi}(a),a)=0$.
			\item[(ii)] If $\mathrm{e}_{\mathrm{WB}}<0$, then for any $|\xi|<\xi_{1}$ and $|a|<a_{1}$, the operator $\mathcal A_{\xi,a}$ has near the origin three purely imaginary eigenvalues.
		\end{itemize}
	\end{thm}
	
	\begin{figure}[htbp]
		\centering
		\includegraphics[width=0.55\textwidth]{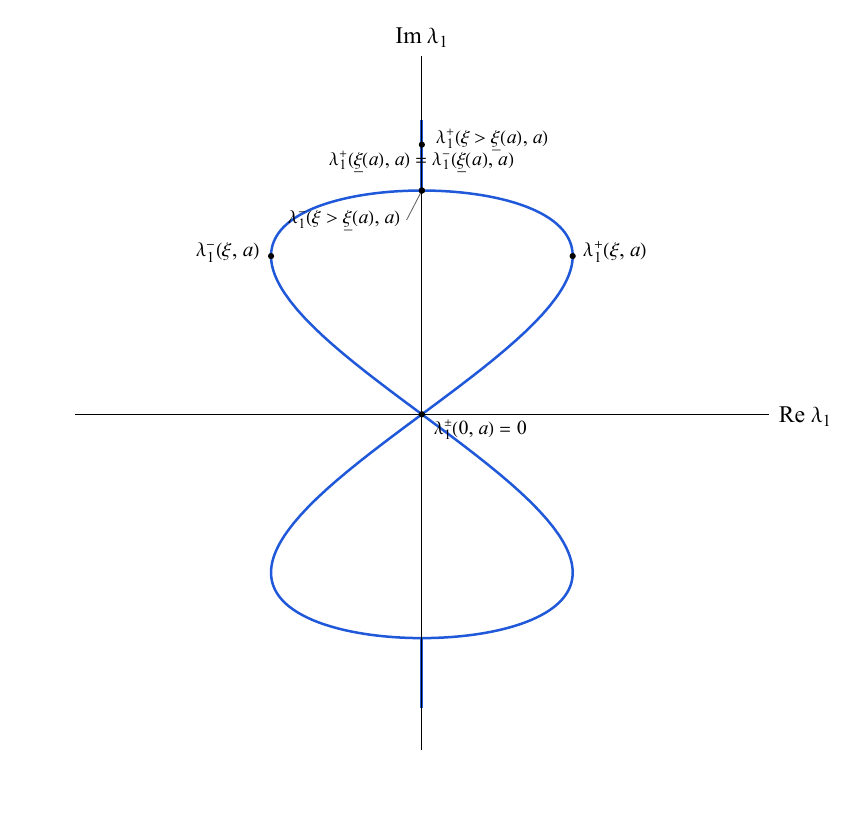}
		\caption{The figure represents $\lambda_{1}^{\pm}(\xi,a)$ in \eqref{lambda_1^pm}. For fixed $0<|a|\ll1$, the branches trace the upper half of the figure eight in $\{\operatorname{Im}\lambda>0\}$ as $\xi$ varies in $(0,\underline{\xi}(a))$, and its reflection across the real axis in $\{\operatorname{Im}\lambda<0\}$ as $\xi$ varies in $(-\underline{\xi}(a),0)$. Beyond the collision points, the branches continue along the imaginary axis.}
		\label{fig:cgCH.figure.eight}
	\end{figure}

	In view of \eqref{Bloch.operator}, the unstable spectrum of $\mathcal A_{a}$ near the origin is completely described by the two curves $\xi\to \lambda_{1}^{\pm}(\xi,a)$. Fix $\mathrm e_{\mathrm{WB}}>0$ and $0<a\ll1$. The discriminant $\Delta_{\mathrm{BF}}(\xi,a)$ of the exact two-dimensional block in Theorem \ref{block-diagonal.main.thm} is positive for $0<\xi<\underline{\xi}(a)$ and vanishes at $\xi=\underline{\xi}(a)$. Hence the two branches have opposite nonzero real parts in the interior, start together at the origin, and meet again on the imaginary axis at the cutoff. Their common imaginary part $y(\xi,a):=\operatorname{Im}\lambda_{1}^{\pm}(\xi,a)$ satisfies
	\[
	\partial_{\xi}y(\xi,a)=\frac{10k^{3}w_{0}^{2}}{(1+k^{2})^{2}}+\mathcal O(a^{2})>0
	\]
	uniformly for $0\leq\xi\leq\underline{\xi}(a)$, since $\underline{\xi}(a)=\mathcal O(a)$ and the remainder is analytic. Thus the second meeting point is nonzero, and neither branch intersects itself before reaching it. Together, the two arcs form a simple closed loop in the closed upper half-plane. By the symmetry relation $\sigma(\mathcal A_{-\xi,a})=\overline{\sigma(\mathcal A_{\xi,a})}$, the corresponding branches for negative $\xi$ form a second loop that is the mirror image of the first across the real axis. The two loops meet only at zero, producing the full figure eight.

\begin{figure}[htbp]
		\centering
		\subfloat[]{%
			\label{fig:ew}
			\includegraphics[width=0.31\textwidth]{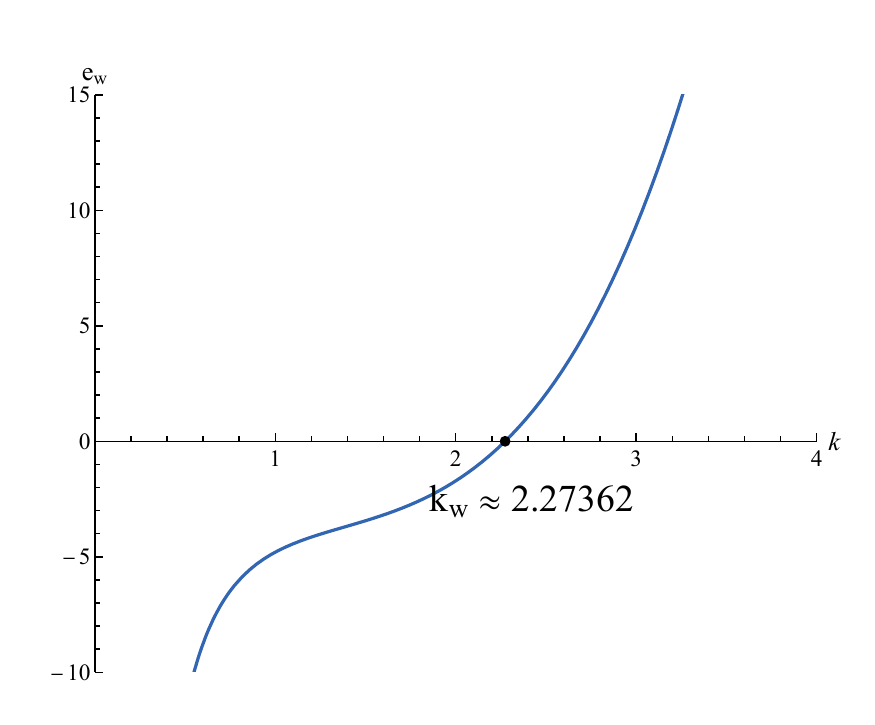}
		}
		\hfill
		\subfloat[]{%
			\label{fig:eb}
			\includegraphics[width=0.31\textwidth]{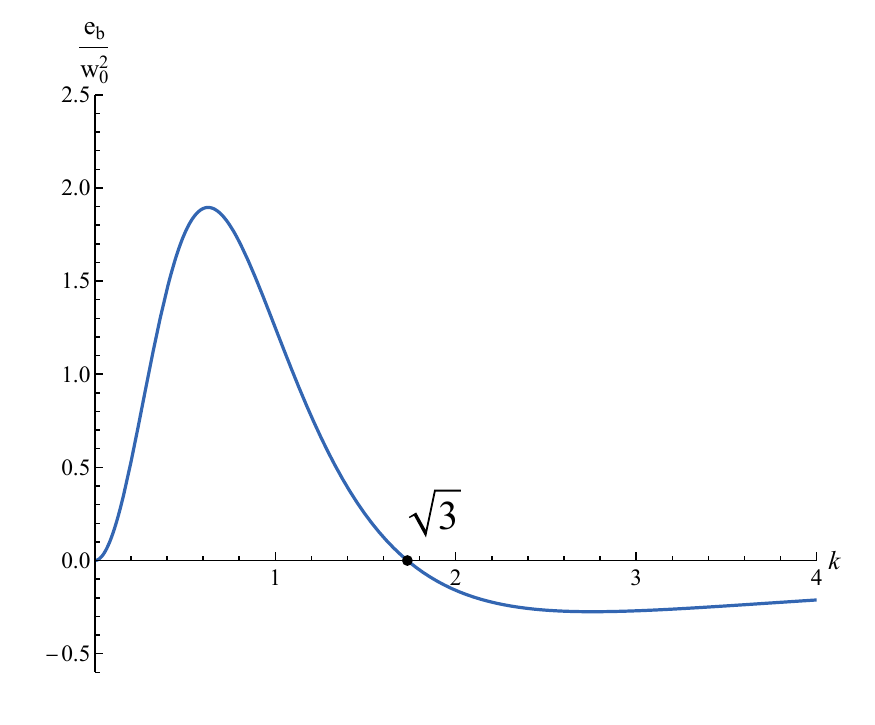}
		}
		\hfill
		\subfloat[]{%
			\label{fig:eWB}
			\includegraphics[width=0.31\textwidth]{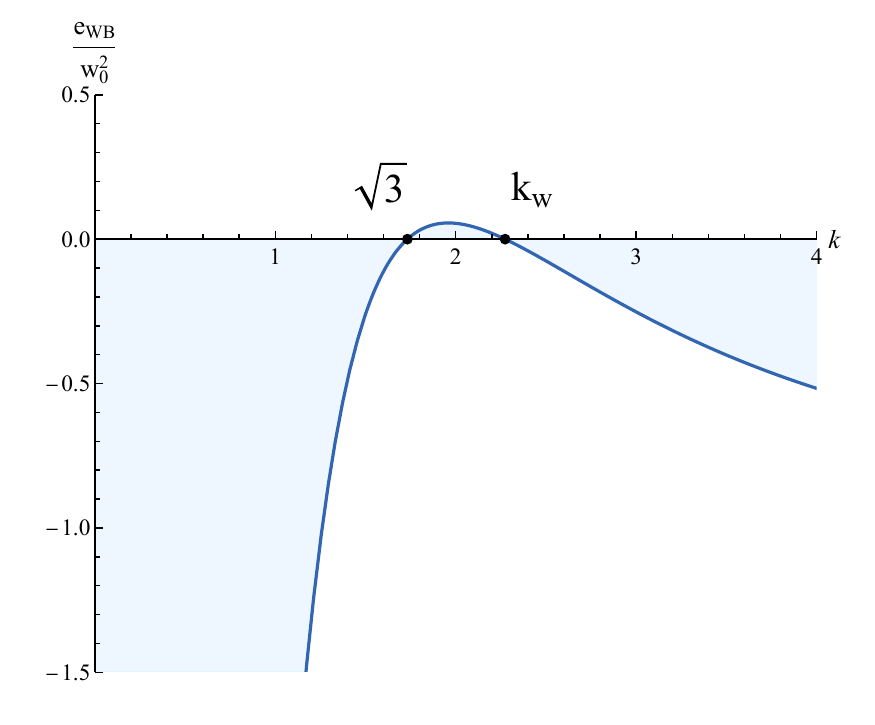}
		}
		\caption{The coefficients (a) $\mathrm{e}_{w}$,
			(b) $\frac{\mathrm{e}_{b}}{w_{0}^{2}}$, and
			(c) $\frac{\mathrm{e}_{\mathrm{WB}}}{w_{0}^{2}}$
			as functions of the wave number $k$. The critical wave numbers are $k=\sqrt{3}$ and $k=k_w\approx 2.273623$.}
		\label{fig:WB}
	\end{figure}

	The dependence of the coefficients $\mathrm{e}_{w}$, $\mathrm{e}_{b}$, and $\mathrm{e}_{\mathrm{WB}}$ on the wave number $k$ is illustrated in Fig.\ref{fig:WB}. Consequently, the Whitham--Benjamin coefficient $\mathrm{e}_{\mathrm{WB}}$ is strictly positive precisely for $\sqrt{3}<k<k_{w}$ and negative outside this interval.
	
	Throughout the paper, $L^{2}(\mathbb{T})$ and $H^{s}(\mathbb{T})$ denote the usual complex-valued periodic Lebesgue and Sobolev spaces. We equip $L^{2}(\mathbb{T})$ with the inner product
	\begin{equation}
		(f,g)_{L^{2}(\mathbb{T})}
		:=
		\frac{1}{\pi}\int_{-\pi}^{\pi}f(z)\overline{g(z)}\,dz.
	\end{equation}
	For $f\in L^{1}(\mathbb{T})$, we use the Fourier convention
	\[
	\sum_{n\in\mathbb{Z}}\hat{f_{n}}e^{inz},\quad
	\hat f_{n}:=\frac{1}{2\pi}\int_{-\pi}^{\pi}f(z)e^{-inz}\,dz.
	\]
	
	The remainder of this paper is organized as follows. In Section \ref{sec:spectrum.near.origin}, we analyze the symmetries of the Bloch operators and the spectral separation near the origin, and state Theorem \ref{block-diagonal.main.thm}. In Section \ref{sec:kato}, we introduce Kato's perturbed basis and reduce the spectral problem to the study of a $3\times3$ Hamiltonian and reversible matrix $\mathrm A_{\xi,a}$. In Section \ref{sec:matrix}, we compute the expansions of the perturbed basis and the matrix $\mathrm A_{\xi,a}$ for sufficiently small $|\xi|$ and $|a|$. Finally, in Section \ref{sec:block}, we rescale the matrix $\mathrm A_{\xi,a}$ and perform a non-perturbative block-diagonalization of $\mathrm A_{\xi,a}$, conjugating it to a new matrix with two decoupled blocks: a purely imaginary scalar and a $2\times 2$ block whose eigenvalues can be computed explicitly. As the Floquet exponent varies, the latter two eigenvalues parametrize the desired figure-eight. Appendix \ref{app:proof.basis} contains the proof of Lemma \ref{lem:expansion.basis}.
	
	\section{The complete spectrum near the origin}\label{sec:spectrum.near.origin}
	In this section, we formulate the spectral reduction in Theorem \ref{block-diagonal.main.thm}. First, we derive the symmetry relations satisfied by the Bloch operators $\mathcal A_{\xi,a}$.
	
	\begin{lemma}\label{symmetric.operator.A}
		Consider the operator $\mathcal A_{a}$ acting in $L^{2}(\mathbb{R})$ in \eqref{def.A_a} and the Bloch operators
		\begin{equation}\label{operator.A}
			\begin{aligned}
				\mathcal A_{\xi,a}
				=&k\left(\partial_{z}+i\xi\right)\left(1-k^{2}\left(\partial_{z}+i\xi\right)^{2}\right)^{-1}\\
				&\left(-k^{2}\left(\partial_{z}+i\xi\right)\left((c-w^{2})\left(\partial_{z}+i\xi\right)\right)+c-6w^{2}+k^{2}w_{z}^{2}+2k^{2}ww_{zz}\right)\\
				=&:\mathcal J_{\xi}\mathcal L_{\xi,a}
			\end{aligned}
		\end{equation}
		acting in $L^{2}(\mathbb{T})$ with $\xi\in(-\frac12,\frac12]$. Then the spectra of $\mathcal A_{\xi,a}$ satisfy
		\begin{equation}
			\sigma\left(\mathcal A_{\xi,a}\right)
			=
			\overline{\sigma\left(\mathcal A_{-\xi,a}\right)}
			=
			-\sigma\left(\mathcal A_{-\xi,a}\right)
			=
			-\overline{\sigma\left(\mathcal A_{\xi,a}\right)} .
		\end{equation}
	\end{lemma}
	
	\begin{proof}
		Define $\overline{\mathcal A_{\xi,a}} f:= \overline{\mathcal A_{\xi,a} \overline{f}}$. Notice that $\mathcal A_{\xi,a}=\overline{\mathcal A_{-\xi,a}}$. Assume that $\alpha$ is an eigenvalue of $\mathcal A_{-\xi,a}$ with associated eigenvector $\phi$. Then we have
		\begin{equation}
			\mathcal A_{\xi,a} \overline{\phi}= \overline{\mathcal A_{-\xi,a}\phi}=\overline{\alpha}\overline{\phi}.
		\end{equation}
		Hence, $\overline{\alpha}$ is an eigenvalue of $\mathcal A_{\xi,a}$.
		
		Let $ \mathcal S$ be the reflection in the imaginary axis
		\begin{equation}\label{reflection.S}
			\mathcal S f(z):=\overline{f(-z)}.
		\end{equation}
		Observe that $\mathcal A_{\xi,a}$ anti-commutes with $\mathcal S$,
		\begin{equation}\label{anti-commutes}
			\left(\mathcal A_{\xi,a}\mathcal Sf\right)(z)=\mathcal A_{\xi,a}\left(\overline{f(-z)}\right)=-\overline{\left(\mathcal A_{\xi,a}f\right)(-z)}=-\left(\mathcal S\mathcal A_{\xi,a}f\right)(z),
		\end{equation}
		since $w$ is even. Assume that $\beta$ is the eigenvalue of $\mathcal A_{\xi,a}$ with associated eigenvector $\psi$. Then we obtain
		\begin{equation}
			\mathcal A_{\xi,a}\mathcal S\psi=-\mathcal S\mathcal A_{\xi,a}\psi=-\overline{\beta} \mathcal S \psi.
		\end{equation}
		Hence, $-\overline{\beta}$ is also an eigenvalue of $\mathcal A_{\xi,a}$. This concludes the proof.
	\end{proof}
	
	\begin{rem}
		For each $\xi\in(-\frac12,\frac12]$, the preceding lemma gives symmetry of $\sigma(\mathcal A_{\xi,a})$ about the imaginary axis. Its conjugation relation between $\xi$ and $-\xi$ also shows that it suffices to consider $\xi\in[0,\frac12]$. Using the terminology of \cite{BMV2022,MR2025}, since $\mathcal A_{\xi,a}=\mathcal J_{\xi}\mathcal L_{\xi,a}$ with $\mathcal J_{\xi}$ skew-adjoint and $\mathcal L_{\xi,a}$ self-adjoint, and in view of \eqref{anti-commutes}, the operator $\mathcal A_{\xi,a}$ is Hamiltonian and reversible with respect to the involution $\mathcal S$, while $\mathcal L_{\xi,a}$ is reversibility preserving.
	\end{rem}
	
	\begin{rem}
		We analyze $\mathcal A_{\xi,a}$ by perturbing the constant-coefficient operator $\mathcal A_{\xi,0}$, whose spectrum is explicitly accessible through Fourier modes. Lemma \ref{symmetric.operator.A} implies that, for sufficiently small $|a|$, multiple eigenvalues of $\mathcal A_{\xi,0}$ colliding on the imaginary axis may give rise to eigenvalues of $\mathcal A_{\xi,a}$ that bifurcate off the imaginary axis and induce spectral instability, whereas perturbations of simple eigenvalues of $\mathcal A_{\xi,0}$ remain purely imaginary.
	\end{rem}
	
	Now, we examine the eigenvalues of multiplicity greater than one for $\mathcal A_{\xi,0}$ and $\mathcal A_{0,a}$.
	
	\noindent{\bf Spectrum of $\mathcal A_{\xi,0}$.} A direct Fourier calculation gives that
	\[
	\mathcal A_{\xi,0}e^{inz}=i\Omega_{n,\xi} \, e^{inz}
	\]
	where
	\begin{equation}\label{Omega}
		\Omega_{n,\xi}=\frac{5k^{3}w_{0}^{2}\left(n+\xi\right)\left(\left(n+\xi\right)^{2}-1\right)}{(k^{2}+1)\left(1+k^{2}\left(n+\xi\right)^{2}\right)}
	\end{equation}
	for each $n\in\mathbb{Z}$ and $\xi\in(-1/2,1/2]$. In particular, the reality of $\Omega_{n,\xi}$ implies that the equilibrium solution $w=w_{0}$ of \eqref{p=2} is spectrally stable. The possible collisions of the unperturbed eigenvalues $i\Omega_{n,\xi}$ are summarized in the following lemma.
	
	\begin{lemma}\label{collision.unperturbed.operator}
		For $\xi\in[0,\frac12]$, the eigenvalues $i\Omega_{n,\xi}$ have the following properties:
		\begin{enumerate}
			\item[(i)] For $\xi=0$, the collision occurs only  at $\Omega_{0,0}=\Omega_{-1,0}=\Omega_{1,0}=0$;
			\item[(ii)] For some $\xi_{0}\in(0,\frac12]$, there exist possible collisions of eigenvalues $i\Omega_{-1,\xi_{0}}$ and $i\Omega_{n,\xi_{0}}, n\geq 1$, and of $i\Omega_{0,\xi_{0}}$ and $i\Omega_{-n,\xi_{0}}, n\geq 2$. Furthermore, if $\xi_{0}\in(0, 1-\frac{{\sqrt{3}}}{3}]$, $i\Omega_{-1,\xi_{0}}$ collides only possibly with $i\Omega_{1,\xi_{0}}$.
			\item[(iii)] For $\xi\in(0,\frac12]$, there holds
			\begin{itemize}
				\item for $k^{2}\leq3$,
				\begin{equation}
					\cdots<\Omega_{-3,\xi}<\Omega_{-2,\xi}<\Omega_{0,\xi}<0<
					\Omega_{-1,\xi}<\Omega_{1,\xi}<\Omega_{2,\xi}<\Omega_{3,\xi}<\cdots;
				\end{equation}
				
				\item for $3<k^{2}\leq 4$, $\Omega_{-1,\xi_{0}}=\Omega_{1,\xi_{0}}$ with $\xi_{0}=\sqrt{1-\frac3 {k^{2}}};$
				\item for $k^{2}\geq 4$, $\Omega_{-2,\xi_{0}}=\Omega_{0,\xi_{0}}$ with $\xi_{0}=1-\sqrt{1-\frac3 {k^{2}}}$.
			\end{itemize}
		\end{enumerate}
	\end{lemma}
	
	For the proof, see \cite[Section 4]{WCHmanuscript}. The same collision classification is also established in \cite[Lemma 3.3]{FGL2026}.
	
	\begin{rem}
		By the preceding lemma, when $k^{2}\le3$, any possible spectral instability can only originate from the triple eigenvalue $\Omega_{0,0}=\Omega_{-1,0}=\Omega_{1,0}=0$. In particular, if modulational instability can be excluded for $|\xi|\ll1$, then the corresponding wave is spectrally stable.
	\end{rem}
	
	\noindent{\bf Spectrum of $\mathcal A_{0,a}$.} In our earlier analysis\cite[Section 5]{WCHmanuscript}, we showed that whenever $0<|a|\ll1$, zero is an eigenvalue of $\mathcal A_{0,a}$ with algebraic multiplicity three and geometric multiplicity two. Moreover, the generalized eigenspace of $\mathcal A_{0,a}$ associated with the eigenvalue $0$ admits the following normalized basis:
	\begin{equation}\label{e:coper_{b}asis}
		\scalebox{0.8}{$\displaystyle
		\left\{
		\begin{aligned}
			\phi_{1}(z;a)
			&:=-\frac{3g}{2c_{0}}\left((\partial_{a}c)(\partial_{g}w)-(\partial_{g}c)(\partial_{a}w)\right)
			=\cos z+2a\left(p_{1}-\frac{w_{0}}{2c_{0}}c_{2}+p_{2}\cos(2z)\right)+\mathcal O(a^{2}),
			\\
			\phi_{2}(z;a)
			&:=-\frac{1}{a}\partial_{z}w=\sin z+2ap_{2}\sin(2z)+\mathcal O(a^{2}),
			\\
			\phi_{3}(z;a)
			&:=\frac{1}{\sqrt{2}}\left(\partial_{g}w_{0}\right)^{-1}\partial_{g}w
			=\frac{1}{\sqrt{2}}\left(1-\frac{a^{2}}{w_{0}}\left(p_{1}+p_{2}\cos(2z)\right)+\mathcal O(a^{3})\right),
		\end{aligned}
		\right.
	    $}
	\end{equation}
	where $\phi_{1}, \phi_{2}$ are eigenvectors, and $\phi_{3}$ is a generalized eigenvector. For $|(\xi,a)|\ll1$, the Bloch operator $\mathcal A_{\xi,a}$ can be viewed as a small perturbation of the constant-coefficient operator $\mathcal A_{0,0}$, with 
	\[
	\left\|\mathcal A_{\xi,a}-\mathcal A_{0,0}\right\|_{H^{1}(\mathbb{T})\to L^{2}(\mathbb{T})}=\mathcal O(|a|+|\xi|)
	\]
	holding uniformly in the operator norm as $|a|,\xi\to 0$. Since zero is an isolated eigenvalue of $\mathcal A_{0,0}$ of algebraic multiplicity three, the standard perturbation theory\cite[Chapter IV, Section 3.5]{Kato1995} ensures spectral continuity between $\mathcal A_{\xi,a}$ and $\mathcal A_{0,0}$. Combining this continuation with Lemma \ref{collision.unperturbed.operator}, we obtain the disjoint spectral decomposition
	\[
	\sigma\left(\mathcal A_{\xi,a}\right) = \sigma_{1}\left(\mathcal A_{\xi,a}\right) \bigcup \sigma_{2}\left(\mathcal A_{\xi,a}\right), \quad \sigma_{1}\left(\mathcal A_{\xi,a}\right) \bigcap \sigma_{2}\left(\mathcal A_{\xi,a}\right)=\emptyset.
	\]
	For sufficiently small $|(\xi,a)|$, the cluster $\sigma_{1}(\mathcal A_{\xi,a})$ consists of three eigenvalues, counted with algebraic multiplicity, arising as continuous perturbations of $i\Omega_{-1,\xi}$, $i\Omega_{0,\xi}$ and $i\Omega_{1,\xi}$. The complementary set $\sigma_{2}(\mathcal A_{\xi,a})$ contains the spectral continuations of $i\Omega_{n,\xi}$ with $|n|\ge2$.
	
	Let $\mathcal V_{\xi,a}$ denote the spectral subspace corresponding to $\sigma_{1}(\mathcal A_{\xi,a})$, which is three-dimensional and invariant under $\mathcal A_{\xi,a}$. The following theorem gives the complete spectral result.
	
	\begin{thm}\label{block-diagonal.main.thm}
		For $k>0, k\neq 2, k^{2}\neq 3$, there exist some constants $a_{1}, \xi_{1}>0$ such that, for any $|a|\le a_{1}$, $0<\xi<\xi_{1}$, the operator $\mathcal A_{\xi,a}:\mathcal V_{\xi,a}\to \mathcal V_{\xi,a}$ can be represented by the $3\times 3$ block-diagonal matrix
		\begin{equation}\label{block-diagonal.matrix}
			\begin{pmatrix}
				\mathrm{U} & \vline & \mathtt{0}\\
				\hline
				\mathtt{0}^{\dagger} & \vline & i\mathrm{g}
			\end{pmatrix},
		\end{equation}
		where $\mathrm{U}$ is a $2\times 2$ matrix of the form
		\begin{equation}\label{matrix.U}
			\begin{aligned}
				\mathrm{U}:=&2ik\xi\left(\frac{5k^{2}}{(k^{2}+1)^{2}}w_{0}^{2}+r_{0}\left(a^{2},\xi a,\xi^{2}\right)\right)I_{2}\\
				&+k\xi
				\begin{pmatrix}
					i\left(a^{2}r_{1}(1)+\xi^{2}r_{2}(1)\right) & \mathrm{e}_{b}+r_{3}(\xi,a)\\
					\frac{\mathrm{e}_{w}}{k^{2}+1}a^{2}\left(1+r_{4}(\xi,a)\right)-\mathrm{e}_{b}\xi^{2}\left(1+r_{5}(\xi,a)\right) & i\xi^{2}r_{6}(1)
				\end{pmatrix},
			\end{aligned}
		\end{equation}
		with $\mathrm{e}_{w}, \mathrm{e}_{b}$ in \eqref{e_{w}} and \eqref{e_{b}}, and $\mathrm{g}$ is the real number
		\begin{equation}\label{g}
			\mathrm{g}:=-k\xi\frac{5k^{2}}{k^{2}+1}w_{0}^{2}+k\xi r(a^{2},\xi^{2}),
		\end{equation}
		and $\mathtt{0}:=(0,0)^{\dagger}$.
		The eigenvalues of $\mathrm{U}$ have the form
		\begin{equation*}
		    \scalebox{0.8}{$\displaystyle
		    \lambda_{1}^{\pm}(\xi,a)=2ik\xi\left(\frac{5k^{2}}{(k^{2}+1)^{2}}w_{0}^{2}+r_{0}\left(a^{2},\xi a,\xi^{2}\right)\right)\pm k\xi\sqrt{\mathrm{e}_{\mathrm{WB}}a^{2}(1+\hat{r}_{1}(\xi,a))-\mathrm{e}_{b}^{2}\xi^{2}(1+\hat{r}_{2}(\xi,a))}
		    $}
		\end{equation*}
		with $\mathrm{e}_{\mathrm{WB}}=\dfrac{\mathrm{e}_{w}\mathrm{e}_{b}}{k^{2}+1}$.
		In particular, they have nontrivial real parts whenever $\xi\neq0$ and the Benjamin--Feir discriminant $\Delta_{\mathrm{BF}}(\xi,a)$ in \eqref{bf.discriminant} is positive.
	\end{thm}
	
	Theorem \ref{main.thm} is a direct consequence of Theorem \ref{block-diagonal.main.thm}, as we now show.
	
	\begin{proof}[Proof of Theorem \ref{main.thm} assuming Theorem \ref{block-diagonal.main.thm}]
		The curve $\underline{\xi}(a)$ in Theorem \ref{main.thm} is implicitly defined by
		\[
		\xi\sqrt{1+\hat{r}_{2}(\xi,a)}=a\sqrt{\frac{\mathrm{e}_{\mathrm{WB}}}{\mathrm{e}_{b}^{2}}} \, \sqrt{1+\hat r_{1}(\xi,a)},
		\]
		which has a unique real analytic solution.
	\end{proof}
	
	\section{Kato's perturbed basis}\label{sec:kato}
	Following the spectral reduction in \cite{BMV2022,MR2025,FGL2026}, we transport the unperturbed spectral subspace by Kato's similarity operator\cite[Chapter II, Section 4]{Kato1995}
	\begin{equation}\label{def.U}
		U_{\xi,a}:=\left(\mathrm{Id}-\left(P_{\xi,a}-P_{0,0}\right)^{2}\right)^{-1/2}\left[P_{\xi,a}P_{0,0}+\left(\mathrm{Id}-P_{\xi,a}\right)\left(\mathrm{Id}-P_{0,0}\right)\right]
	\end{equation}
	to construct a basis of $\mathcal V_{\xi,a}$. The operator
	\begin{equation}
		P_{\xi,a}:=-\frac{1}{2\pi i}\oint_{\Gamma}\left(\mathcal A_{\xi,a}-\lambda\right)^{-1}\,d\lambda: L^{2}(\mathbb{T}) \rightarrow H^{1}(\mathbb{T})
	\end{equation}
	is the Riesz projection, so that $P_{\xi,a}^{2}=P_{\xi,a}$. Here $\Gamma$ belongs to the resolvent set of the operator $\mathcal A_{\xi,a}$ in \eqref{operator.A}. The corresponding spectral subspace is
	\[
	\mathcal V_{\xi,a}=\mathrm{Ran}\left(P_{\xi,a}\right).
	\]
	The analyticity of $\mathcal A_{\xi,a}$ implies that both $P_{\xi,a}$ and $U_{\xi,a}$ depend analytically on $(\xi,a)$ near $(0,0)$.
	The properties used below are
	\begin{align}
		&\mathcal A_{\xi,a}:\mathcal V_{\xi,a} \rightarrow \mathcal V_{\xi,a},\label{V.invariance.property}\\
		&\sigma\left(\mathcal A_{\xi,a}\right) \cap\{z \in \mathbb{C} \, \text {inside} \, \Gamma\}=\sigma\left(\mathcal A_{\xi,a}|_{ \mathcal V_{\xi,a}}\right)=\sigma_{1}\left(\mathcal A_{\xi,a}\right),\\
		&\mathcal V_{\xi,a}=U_{\xi,a} \mathcal V_{0,0},\label{def.V_{xi,a}}\\
		&U_{0,a}\, \text{is real, whereas}\, \dot{U}_{0,a}:=\partial_{\xi} U_{\xi,a}|_{\xi=0} \, \text{is purely imaginary}.\label{purely.imaginary}
	\end{align}
	These properties follow by applying the same argument as in \cite[Lemma 3.1]{BMV2022} to the present setting.
	
	For $\xi\neq 0$, we define
	\[
	\mathcal E_{\xi}:=\mathcal J_{\xi}^{-1}: H^{1}(\mathbb{T})\to L^{2}(\mathbb{T}).
	\]
	More precisely, $\mathcal E_{\xi}$ is the Fourier multiplier determined by
	\[
	\mathcal E_{\xi} e^{inz}
	=
	\frac{1+k^{2}(n+\xi)^{2}}{ik(n+\xi)} \, e^{inz}, \quad n\in\mathbb{Z}.
	\]
	
	At $\xi=0$, the constants form the kernel of $\mathcal J_{0}=k\partial_{z}(1-k^{2}\partial_{z}^{2})^{-1}$. Then the operator $\mathcal J_{0}$ is invertible in the mean-zero Sobolev spaces, denoted by
	\[
	H_{0}^{s}(\mathbb{T}):=\left\{u\in H^{s}(\mathbb{T}): \int_{\mathbb{T}}u(x)\,dx=0\right\}.
	\]
	In particular, we set
	\[
	\mathcal E_{0}:=\mathcal J_{0}^{-1}: H_{0}^{1}(\mathbb{T}) \rightarrow L_{0}^{2}(\mathbb{T}).
	\]
	
	The notions of a $\xi$-symplectic and reversible basis are specified below.
	\begin{definition}[$\xi$-symplectic and reversible basis]\label{def.basis}
		A linearly independent set $\left\{f_{1}^{+}, f_{1}^{-}, f_{0}^{+}\right\}$ is
		\begin{enumerate}
			\item[(i)] $\xi$-symplectic, $\xi \neq 0$, if one has
			\begin{equation}
				\scalebox{0.8}{$\displaystyle
				\begin{aligned}
					&\left(\mathcal E_{\xi}f_{1}^{+},f_{1}^{+}\right)=\left(\mathcal E_{\xi}f_{1}^{-},f_{1}^{-}\right)=\frac{1}{k}\left(i\xi  \left(\frac{1}{1-\xi^{2}}-k^{2}\right)\right), \quad \left(\mathcal E_{\xi}f_{0}^{+},f_{0}^{+}\right)=\frac{1}{k}\left(-i\left(\frac{1}{\xi}+k^{2}\xi\right)\right),\\
					&\left(\mathcal E_{\xi}f_{1}^{+},f_{1}^{-}\right)=-\left(\mathcal E_{\xi}f_{1}^{-},f_{1}^{+}\right)=\frac{1}{k}\left(\frac{1}{1-\xi^{2}}+k^{2}\right), \quad \left(\mathcal E_{\xi} f_{0}^{+},f_{1}^{+}\right)=\left(\mathcal E_{\xi}f_{0}^{+},f_{1}^{-}\right)=0,
				\end{aligned}
			    $}
			\end{equation}
			and $0$-symplectic, if both $f_{1}^{+}, f_{1}^{-}\in L_{0}^{2}(\mathbb{T})$, $f_{0}^{+}-\frac{1}{\sqrt{2}}\in L_{0}^{2}(\mathbb T)$ and
			\begin{equation}\label{E0fm}
				\left(\mathcal E_{0} f_{1}^{+},f_{1}^{-}\right)=-\left(\mathcal E_{0} f_{1}^{-},f_{1}^{+}\right)=\frac{1}{k}\left(1+k^{2}\right), \quad \left(\mathcal E_{0} f_{1}^{+},f_{1}^{+}\right)=\left(\mathcal E_{0} f_{1}^{-},f_{1}^{-}\right)=0.
			\end{equation}
			\item[(ii)] reversible if $\mathcal Sf_{1}^{+}=f_{1}^{+}, \mathcal Sf_{1}^{-}=-f_{1}^{-}, \mathcal Sf_{0}^{+}=f_{0}^{+}$, and $\mathcal S$ is given in \eqref{reflection.S}.
		\end{enumerate}
	\end{definition}
	
	\begin{rem}
		The basis $f_{1}^{+}=\cos z, f_{1}^{-}=\sin z, f^{+}_{0}=\frac{1}{\sqrt{2}}$ of $\mathcal V_{0,0}$ is $\xi$-symplectic for any $\xi\in [0,\frac12]$.
	\end{rem}
	
	We next record the parity structure of a reversible basis. Here $even(z)$ denotes a real-valued, even, $2\pi$-periodic function, whereas $odd(z)$ denotes a real-valued, odd, $2\pi$-periodic function.
	
	\begin{lemma}
		Let $\{f_{1}^{+}, f_{1}^{-}, f_{0}^{+}\}$ be a reversible basis according to Definition \ref{def.basis}. Then
		\begin{equation}\label{parity.property.basis}
			f_{1}^{+}(z)=even(z)+i \, odd(z), f_{1}^{-}(z)=odd(z)+i \, even(z), f_{0}^{+}(z)=even(z)+i \, odd(z).
		\end{equation}
	\end{lemma}
	
	\begin{proof}
		Assume $f_{1}^{+}(z)=a(z)+ib(z)$, where $a(z), b(z)$ are real functions. Since $\mathcal Sf_{1}^{+}(z)=f_{1}^{+}(z)$ and $\mathcal S f_{1}^{+}(z)=\overline{f_{1}^{+}(-z)}$, we have
		\[
		f_{1}^{+}(z)=a(z)+ib(z)=\mathcal Sf_{1}^{+}(z)=a(-z)-ib(-z).
		\]
		This implies that $a(z)$ is even and $b(z)$ is odd. The other cases are similar.
	\end{proof}
	
	The invariance property \eqref{V.invariance.property} allows us to represent the restriction of $\mathcal A_{\xi,a}$ to $\mathcal V_{\xi,a}$ directly in any $\xi$-symplectic and reversible basis. Let
	\[
	F=\{f_{1}^{+},f_{1}^{-},f_{0}^{+}\}
	\]
	be a $\xi$-symplectic and reversible basis of $\mathcal V_{\xi,a}$. Since $\mathcal V_{\xi,a}$ is invariant under $\mathcal A_{\xi,a}$, for each $f_{m'}^{\sigma'}\in F$ there exist unique coefficients $\mathrm A_{m,m'}^{\sigma,\sigma'}$ such that
	\begin{equation}\label{matrix.coordinate.expansion}
		\mathcal A_{\xi,a}f_{m'}^{\sigma'}
		=
		\sum_{(m,\sigma)\in\{(1,+),(1,-),(0,+)\}}
		\mathrm A_{m,m'}^{\sigma,\sigma'}f_{m}^{\sigma}.
	\end{equation}
	We denote by $\mathrm A_{\xi,a}$ the corresponding $3\times 3$ coordinate matrix.
	
	Suppose first that $\xi\neq 0$. Applying $\mathcal E_{\xi}=\mathcal J_{\xi}^{-1}$ to \eqref{matrix.coordinate.expansion}, using
	\[
	\mathcal A_{\xi,a}=
	\mathcal J_{\xi} \mathcal L_{\xi,a},
	\]
	we have
	\[
	\mathcal L_{\xi,a}f_{m'}^{\sigma'}=\mathcal E_{\xi} \mathcal A_{\xi,a}f_{m'}^{\sigma'}= \sum_{(m,\sigma)\in\{(1,+),(1,-),(0,+)\}}
	\mathrm A_{m,m'}^{\sigma,\sigma'} \mathcal E_{\xi}f_{m}^{\sigma}.
	\]
	Taking the $L^{2}$-inner product with the elements of $F$, we obtain
	\[
	\begin{pmatrix}
		\left(\mathcal L_{\xi,a}f_{m'}^{\sigma'},f_{1}^{+}\right)\\
		\left(\mathcal L_{\xi,a}f_{m'}^{\sigma'},f_{1}^{-}\right)\\
		\left(\mathcal L_{\xi,a}f_{m'}^{\sigma'},f_{0}^{+}\right)\\
	\end{pmatrix}
	=
	\begin{pmatrix}
		\left(\mathcal E_{\xi}f_{1}^{+},f_{1}^{+}\right) & \left(\mathcal E_{\xi}f_{1}^{-},f_{1}^{+}\right) &
		\left(\mathcal E_{\xi}f_{0}^{+},f_{1}^{+}\right)\\
		\left(\mathcal E_{\xi}f_{1}^{+},f_{1}^{-}\right) & \left(\mathcal E_{\xi}f_{1}^{-},f_{1}^{-}\right) &
		\left(\mathcal E_{\xi}f_{0}^{+},f_{1}^{-}\right)\\
		\left(\mathcal E_{\xi}f_{1}^{+},f_{0}^{+}\right) & \left(\mathcal E_{\xi}f_{1}^{-},f_{0}^{+}\right) &
		\left(\mathcal E_{\xi}f_{0}^{+},f_{0}^{+}\right)
	\end{pmatrix}
	\begin{pmatrix}
		\mathrm A_{1,m'}^{+,\sigma'}\\
		\mathrm A_{1,m'}^{-,\sigma'}\\
		\mathrm A_{0,m'}^{+,\sigma'}
	\end{pmatrix}.
	\]
	i.e.
	\[
	\mathrm L_{\xi,a}
	=
	\mathrm E_{\xi}\,\mathrm A_{\xi,a},
	\]
	where
	\[
	\mathrm E_{\xi}
	:=
	\begin{pmatrix}
		(\mathcal E_{\xi} f_{1}^{+},f_{1}^{+}) &
		(\mathcal E_{\xi} f_{1}^{-},f_{1}^{+}) &
		(\mathcal E_{\xi} f_{0}^{+},f_{1}^{+})
		\\
		(\mathcal E_{\xi} f_{1}^{+},f_{1}^{-}) &
		(\mathcal E_{\xi} f_{1}^{-},f_{1}^{-}) &
		(\mathcal E_{\xi} f_{0}^{+},f_{1}^{-})
		\\
		(\mathcal E_{\xi} f_{1}^{+},f_{0}^{+}) &
		(\mathcal E_{\xi} f_{1}^{-},f_{0}^{+}) &
		(\mathcal E_{\xi} f_{0}^{+},f_{0}^{+})
	\end{pmatrix},
	\]
	and
	\begin{equation}\label{matrix.L}
		\mathrm L_{\xi,a}
		:=
		\begin{pmatrix}
			(\mathcal L_{\xi,a}f_{1}^{+},f_{1}^{+}) &
			(\mathcal L_{\xi,a}f_{1}^{-},f_{1}^{+}) &
			(\mathcal L_{\xi,a}f_{0}^{+},f_{1}^{+})
			\\
			(\mathcal L_{\xi,a}f_{1}^{+},f_{1}^{-}) &
			(\mathcal L_{\xi,a}f_{1}^{-},f_{1}^{-}) &
			(\mathcal L_{\xi,a}f_{0}^{+},f_{1}^{-})
			\\
			(\mathcal L_{\xi,a}f_{1}^{+},f_{0}^{+}) &
			(\mathcal L_{\xi,a}f_{1}^{-},f_{0}^{+}) &
			(\mathcal L_{\xi,a}f_{0}^{+},f_{0}^{+})
		\end{pmatrix}.
	\end{equation}
	
	For $\xi\neq 0$, by Definition \ref{def.basis},
	\[
	\mathrm E_{\xi}
	=\frac{1}{k}
	\begin{pmatrix}
		\displaystyle
		i\xi\left(\frac{1}{1-\xi^{2}}-k^{2}\right)
		&
		\displaystyle
		-\left(\frac{1}{1-\xi^{2}}+k^{2}\right)
		&0
		\\[3mm]
		\displaystyle
		\frac{1}{1-\xi^{2}}+k^{2}
		&
		\displaystyle
		i\xi\left(\frac{1}{1-\xi^{2}}-k^{2}\right)
		&0
		\\[3mm]
		0&0&
		\displaystyle
		-i\left(\frac{1}{\xi}+k^{2}\xi\right)
	\end{pmatrix}.
	\]
	A direct computation gives
	\[
	\mathrm E_{\xi}^{-1}=\mathrm J_{\xi},
	\]
	where
	\begin{equation}\label{matrix.J}
		\scalebox{0.8}{$\displaystyle
		\mathrm J_{\xi}
		:=k
		\begin{pmatrix}
			\displaystyle
			\frac{i\xi\left(k^{2}(\xi^{2}-1)+1\right)}
			{k^{4}(\xi^{2}-1)^{2}+2k^{2}(\xi^{2}+1)+1}
			&
			\displaystyle
			\frac{1-k^{2}(\xi^{2}-1)}
			{k^{4}(\xi^{2}-1)^{2}+2k^{2}(\xi^{2}+1)+1}
			&0
			\\[4mm]
			\displaystyle
			\frac{k^{2}(\xi^{2}-1)-1}
			{k^{4}(\xi^{2}-1)^{2}+2k^{2}(\xi^{2}+1)+1}
			&
			\displaystyle
			\frac{i\xi\left(k^{2}(\xi^{2}-1)+1\right)}
			{k^{4}(\xi^{2}-1)^{2}+2k^{2}(\xi^{2}+1)+1}
			&0
			\\[4mm]
			0&0&
			\displaystyle
			\frac{i\xi}{k^{2}\xi^{2}+1}
		\end{pmatrix}.
     	$}
	\end{equation}
	Consequently,
	\begin{equation}\label{matrix.A}
		\mathrm A_{\xi,a}=\mathrm J_{\xi}\mathrm L_{\xi,a}.
	\end{equation}
	
	At $\xi=0$, Definition \ref{def.basis} gives
	\[
	f_{1}^{\pm}\in L_{0}^{2}(\mathbb T),
	\quad
	f_{0}^{+}-\frac{1}{\sqrt{2}}\in L_{0}^{2}(\mathbb T).
	\]
	Since $\mathcal A_{0,a}=\mathcal J_{0}\mathcal L_{0,a}$ has range contained in $L_{0}^{2}(\mathbb T)$ and $\mathcal V_{0,a}$ is invariant under $\mathcal A_{0,a}$, for each $f_{m}^{\sigma}$ with $(m,\sigma) \in\{(1,+),(1,-),(0,+)\}$ there exist coefficients $\alpha_{m}^{\sigma},\beta_{m}^{\sigma}$ such that
	\[
	\mathcal A_{0,a}f_{m}^{\sigma}=\alpha_{m}^{\sigma} f_{1}^{+}+\beta_{m}^{\sigma} f_{1}^{-}.
	\]
	The identity
	\[
	\mathcal E_{0}\mathcal J_{0}g=g-\frac{1}{2\pi}\int_{-\pi}^{\pi}g(z)\,dz, \quad g\in L^{2}(\mathbb T)
	\]
	and the zero average properties of $f_{1}^{\pm}$ imply that
	\[
	(\mathcal E_{0}\mathcal A_{0,a}f_{m}^{\sigma},f_{1}^{\pm})
	=(\mathcal L_{0,a}f_{m}^{\sigma},f_{1}^{\pm}).
	\]
	Using \eqref{E0fm}, we obtain
	\[
	\alpha_{m}^{\sigma}=\frac{k}{1+k^{2}}(\mathcal L_{0,a}f_{m}^{\sigma},f_{1}^{-}),
	\quad
	\beta_{m}^{\sigma}=-\frac{k}{1+k^{2}}(\mathcal L_{0,a}f_{m}^{\sigma},f_{1}^{+}).
	\]
	Thus
	\[
	\mathrm{A}_{0,a}=\mathrm{J}_{0}\mathrm{L}_{0,a}, \quad \mathrm{J}_{0}
	=k
	\begin{pmatrix}
		0&\dfrac1{1+k^{2}}&0\\[2mm]
		-\dfrac1{1+k^{2}}&0&0\\
		0&0&0
	\end{pmatrix},
	\]
	which agrees with \eqref{matrix.J} evaluated at $\xi=0$. Hence \eqref{matrix.A} also holds at $\xi=0$.
	
	Moreover, as
	\[
	(f,g)=\overline{(\mathcal Sf,\mathcal Sg)}
	\]
	for any $f,g\in L^{2}(\mathbb{T})$, the reversibility of the basis and the reversibility preserving property of $\mathcal L_{\xi,a}$ imply
	\[
	(\mathcal L_{\xi,a}f_{m}^{\sigma},f_{m'}^{\sigma'})
	=
	\sigma\sigma'
	\overline{(\mathcal L_{\xi,a}f_{m}^{\sigma},f_{m'}^{\sigma'})}.
	\]
	Therefore,
	\[
	(\mathcal L_{\xi,a}f_{m}^{\sigma},f_{m'}^{\sigma'})
	\in
	\begin{cases}
		\mathbb{R}, & \sigma\sigma'=1,\\
		i\mathbb{R}, & \sigma\sigma'=-1,
	\end{cases}
	\quad
	(m,\sigma),(m',\sigma')
	\in
	\{(1,+),(1,-),(0,+)\}.
	\]
	
	Summarizing the above discussion, we obtain the following lemma.
	
	\begin{lemma}[Matrix representation of $\mathcal A_{\xi,a}$ on $\mathcal V_{\xi,a}$]\label{matrix.representation}
		Let
		\[
		F=\{f_{1}^{+},f_{1}^{-},f_{0}^{+}\}
		\]
		be a $\xi$-symplectic and reversible basis of $\mathcal V_{\xi,a}$ according to Definition \ref{def.basis}. Then the $3\times3$ matrix representing the Hamiltonian and reversible operator
		$
		\mathcal A_{\xi,a}=\mathcal J_{\xi} \mathcal L_{\xi,a}
		$
		on $\mathcal V_{\xi,a}$ with respect to $F$ is
		\[
		\mathrm A_{\xi,a}
		=
		\mathrm J_{\xi}\mathrm L_{\xi,a},
		\]
		where $\mathrm J_{\xi}$ and $\mathrm L_{\xi,a}$ are given by \eqref{matrix.J} and \eqref{matrix.L}, respectively. Moreover,
		\[
		(\mathcal L_{\xi,a}f_{m}^{\sigma},f_{m'}^{\sigma'})
		\in
		\begin{cases}
			\mathbb{R}, & \sigma\sigma'=1,\\
			i\mathbb{R}, & \sigma\sigma'=-1,
		\end{cases}
		\quad
		(m,\sigma),(m',\sigma')
		\in
		\{(1,+),(1,-),(0,+)\}.
		\]
	\end{lemma}
	
	Following the terminology in \cite{BMV2022,MR2025}, $\mathrm J_{\xi}$ is \emph{reversible}, $\mathrm L_{\xi,a}$ is \emph{reversibility preserving}, and $\mathrm A_{\xi,a}$ is \emph{Hamiltonian} and \emph{reversible}. Our subsequent analysis concerns the regime $|\xi|\ll1$. In this regime, the matrix $\mathrm J_{\xi}$ in \eqref{matrix.J} admits the expansion
	
	\begin{equation}\label{matrix.J.Taylor.expansion}
		\scalebox{0.8}{$\displaystyle
		\mathrm J_{\xi}
		=k
		\begin{pmatrix}
			\displaystyle
			i\left(\frac{(1-k^{2})\xi}
			{(k^{2}+1)^{2}}+r_{1}(\xi^{3})\right)
			&
			\displaystyle
			\frac{1}{k^{2}+1}+\frac{k^{2}(k^{2}-3)\xi^{2}}{(k^{2}+1)^{3}}+r_{2}(\xi^{4})
			&0
			\\[4mm]
			\displaystyle
			-\left(\frac{1}{k^{2}+1}+\frac{k^{2}(k^{2}-3)\xi^{2}}{(k^{2}+1)^{3}}+r_{2}(\xi^{4})\right)
			&
			\displaystyle
			i\left(\frac{(1-k^{2})\xi}
			{(k^{2}+1)^{2}}+r_{1}(\xi^{3})\right)
			&0
			\\[4mm]
			0&0&
			\displaystyle
			i\left(\xi+r_{3}(\xi^{3})\right)
		\end{pmatrix}.
		$}
	\end{equation}
	
	\section{Matrix representation of $\mathcal A_{\xi,a}$ on $\mathcal V_{\xi,a}$}\label{sec:matrix}
	In this section, we employ the transformation operators $U_{\xi,a}$ introduced above to construct a symplectic and reversible basis for $\mathcal V_{\xi,a}$. With respect to this basis, Proposition \ref{matrix.L.expression} provides the $3\times 3$ Hamiltonian and reversible matrix representation of the restricted operator $\mathcal A_{\xi,a}: \mathcal V_{\xi,a} \to \mathcal V_{\xi,a}$.
	
	The unperturbed subspace is $\mathcal V_{0,0}=\mathrm{span}\{f_{1}^{+},f_{1}^{-},f_{0}^{+}\}:=\mathrm{span}\{\cos z,\sin z,1/\sqrt{2}\}$. In view of \eqref{def.V_{xi,a}}, transporting these vectors by $U_{\xi,a}$ gives
	\[
	\mathcal V_{\xi,a}=\mathrm{span}\left\{f_{1}^{+}(\xi,a), f_{1}^{-}(\xi,a), f_{0}^{+}(\xi,a)\right\},
	\]
	where
	\begin{equation}\label{symplectic.basis}
		f_{m}^{\sigma}(\xi,a):=U_{\xi,a} f_{m}^{\sigma}, \quad (m,\sigma) \in\{(1,+),(1,-),(0,+)\}.
	\end{equation}
	Each vector $f_{m}^{\sigma}(\xi,a)$ depends analytically on $(\xi,a)$.
	The operator $U_{\xi,a}$ defined in \eqref{def.U} is symplectic by the same argument as in \cite[Lemma 3.4]{MR2025}, i.e.,
	\[
	U_{\xi,a}^* \mathcal E_{\xi} U_{\xi,a}=\mathcal E_{\xi} \quad \text{for} \, \xi\neq 0, \quad U_{0,a}^* \mathcal E_{0} U_{0,a}=\mathcal E_{0} \quad \text{in}\, L_{0}^{2}(\mathbb{T}),
	\]
	and $U_{\xi,a}$ also preserves reversibility. Consequently, 
	\begin{equation}\label{symplectic.property}
		\left(\mathcal E_{\xi} U_{\xi,a} f_{m}^{\sigma}, U_{\xi,a} f_{m'}^{\sigma'}\right)
		=(\mathcal E_{\xi} f_{m}^{\sigma},f_{m'}^{\sigma'}).
	\end{equation}
	At $\xi=0$, to establish the zero average properties, first notice that
	\begin{equation}\label{f1+.zero.ave}
		(f_{1}^{+}(0,a),1)=(U_{0,a}f_{1}^{+},1)=\frac{1}{k}(1+k^{2})(U_{0,a}\mathcal J_{0}f_{1}^{-},1)=\frac{1}{k}(1+k^{2})(\mathcal J_{0}U_{0,a}^{-*}f_{1}^{-},1)=0,
	\end{equation}
	and
	\begin{equation}\label{f1-.zero.ave}
		(f_{1}^{-}(0,a),1)=(U_{0,a}f_{1}^{-},1)=-\frac{1}{k}(1+k^{2})(U_{0,a}\mathcal J_{0}f_{1}^{+},1)=-\frac{1}{k}(1+k^{2})(\mathcal J_{0}U_{0,a}^{-*}f_{1}^{+},1)=0.
	\end{equation}
	Since $\mathcal A_{0,a}$ has range contained in $L_{0}^{2}(\mathbb T)$, the resolvent equation gives
	\[
	\left((\mathcal A_{0,a}-\lambda)^{-1}f,1\right)
	=-\frac{1}{\lambda}(f,1),
	\quad \lambda\in\Gamma,\, f\in L^{2}(\mathbb T).
	\]
	Integrating along $\Gamma$ and applying the residue theorem, we obtain
	\[
	(P_{0,a}f,1)=(f,1),
	\]
	and then
	\[
	\left((P_{0,a}-P_{0,0})f,1\right)=0.
	\]
	Consequently,
	\[
	\left(
	\left(\mathrm{Id}-(P_{0,a}-P_{0,0})^{2}\right)^{-1/2}f,1
	\right)
	=(f,1).
	\]
	Since $P_{0,0}(\frac{1}{\sqrt{2}})=\frac{1}{\sqrt{2}}$, the definition of $U_{0,a}$ gives
	\[
	f_{0}^{+}(0,a)
	=\left(\mathrm{Id}-(P_{0,a}-P_{0,0})^{2}\right)^{-1/2}
	P_{0,a}\frac{1}{\sqrt2}.
	\]
	It follows that
	\begin{equation}\label{f0+.zero.ave}
		\left(f_{0}^{+}(0,a)-\frac1{\sqrt2},1\right)
		=\left(P_{0,a}\frac1{\sqrt2}-\frac1{\sqrt2},1\right)
		=0.
	\end{equation}
	Equations \eqref{f1+.zero.ave}--\eqref{f0+.zero.ave} imply that $f_{1}^{\pm}(0,a)\in L_{0}^{2}(\mathbb T), f_{0}^{+}(0,a)-\frac{1}{\sqrt{2}}\in L_{0}^{2}(\mathbb T)$. Together with \eqref{symplectic.property}, these properties establish the $\xi$-symplectic property of the Kato basis
	\[
	\mathrm F:=\{f_{1}^{+}(\xi,a),f_{1}^{-}(\xi,a),f_{0}^{+}(\xi,a)\}.
	\]
	Moreover, the identity
	\[
	\mathcal{S}f_{m}^{\sigma}(\xi,a)=\mathcal{S}U_{\xi,a}f_{m}^{\sigma}=U_{\xi,a}\mathcal{S}f_{m}^{\sigma}=\sigma U_{\xi,a} f_{m}^{\sigma}=\sigma f_{m}^{\sigma}(\xi,a)
	\]
	shows that the transported basis $\mathrm F$ is reversible.
	
	The following lemma gives the expansion of $f_{m}^{\sigma}(\xi,a)$ with respect to $\xi,a$.
	
	\begin{lemma}[Expansion of the basis $\mathrm F$]\label{lem:expansion.basis}
		The basis vectors $f_{m}^{\sigma}(\xi,a)$ defined in \eqref{symplectic.basis} have the following expansions for sufficiently small $\xi$ and $a$:
		\begin{equation}\label{eq:expansion.basis}
			\begin{aligned}
				& f_{1}^{+}(\xi,a)=\cos z+2ap_{2}\cos(2z)-2i\xi ap_{4}\sin(2z)+a^{2}even_{0}(z)+\mathcal O\left(\xi^{2}a,\xi a^{2},a^{3}\right),\\
				& f_{1}^{-}(\xi,a)=\sin z+2ap_{2}\sin(2z)+2i\xi ap_{4}\cos(2z)+a^{2}odd_{0}(z)+\mathcal O\left(\xi^{2} a,\xi a^{2},a^{3}\right),\\
				& f_{0}^{+}(\xi,a)=\frac{1}{\sqrt{2}}+a^{2}even_{1}(z)+\mathcal O\left(\xi^{2}a,\xi a^{2},a^{3}\right),
			\end{aligned}
		\end{equation}
		where $even_{0}(z)$ is a real-valued, even function with zero average, and $odd_{0}(z)$ is a real-valued, odd function with zero average, while
		\[
		even_{1}(z)=-\frac{p_{2}}{\sqrt{2}w_{0}}\cos(2z),
		\]
		where $p_{2}$ is given in \eqref{p2.zw}, and $p_{4}=\dfrac{2-k^{4}}{10k^{2}w_{0}}$.
		
		Finally, one has the expansions
		\begin{equation}\label{partial.xi.f}
			\begin{aligned}
				\partial_{\xi}f_{1}^{+}(0,a)&=-2iap_{4}\sin(2z)+\mathcal O(a^{2}), \quad \partial_{\xi}f_{1}^{-}(0,a)=2iap_{4}\cos(2z)+\mathcal O(a^{2}),\\
				\partial_{\xi}f_{0}^{+}(0,a)&=\mathcal O(a^{2}), \quad \partial^{2}_{\xi}f_{m}^{\sigma}(0,a)=\mathcal O(a).
			\end{aligned}
		\end{equation}
	\end{lemma}
	
	The proof is given in Appendix \ref{app:proof.basis}.
	
	\begin{prop}\label{matrix.L.expression}
		The restriction of the Hamiltonian and reversible operator $\mathcal A_{\xi,a}$ in the symplectic and reversible basis $\left\{f_{1}^{+}(\xi,a), f_{1}^{-}(\xi,a), f_{0}^{+}(\xi,a)\right\}$ of $\mathcal{V}_{\xi,a}$, defined in \eqref{symplectic.basis}, has the following $3\times3$ Hamiltonian-reversible representation:
		\begin{equation}
			\mathrm{A}_{\xi,a}=\mathrm{J}_{\xi} \mathrm{L}_{\xi,a}.
		\end{equation}
		Here $\mathrm{J}_{\xi}$ is specified in \eqref{matrix.J.Taylor.expansion} and the self-adjoint matrix $\mathrm{L}_{\xi,a}$, compatible with reversibility, is partitioned as
		\begin{equation}
			\mathrm{L}_{\xi,a}=
			\begin{pmatrix}
				E & \vline & \mathrm{f}\\
				\hline
				\mathrm{f}^{\dagger} & \vline & g
			\end{pmatrix}.
		\end{equation}
		Here $E$ is the $2\times 2$ selfadjoint matrix
		\begin{equation}
			E=\begin{pmatrix}
				-\mathrm{e}_{11}a^{2}(1+r_{1}'(a))+\mathrm{e}_{22}\xi^{2}(1+r_{1}''(\xi,a)) & -i\xi\left(2\mathrm{e}_{22}+r_{2}(a^{2},\xi a,\xi^{2})\right)\\
				i\xi\left(2\mathrm{e}_{22}+r_{2}(a^{2},\xi a,\xi^{2})\right) & \mathrm{e}_{22}\xi^{2}\left(1+r_{4}(\xi,a)\right)
			\end{pmatrix},
		\end{equation}
		where the vector $\mathrm{f}$ and the number $g$ are given by
		\begin{equation}
			\mathrm{f}=\binom{-\sqrt{2}w_{0}(k^{2}+6)a\left(1+r_{3}(a^{2},\xi^{2})\right)}{-i\xi a\sqrt{2}k^{2}w_{0}\left(1+r_{5}(\xi,a)\right)}, \quad g=\mathrm{e}_{33}+\mathrm{g}_{33}a^{2}+\mathrm{e}_{22}\xi^{2}+r_{6}(a^{3},\xi^{2}a,\xi^{3}),
		\end{equation}
		with
		\begin{equation}\label{coeff.cgch}
			\begin{aligned}
				\mathrm{e}_{11}&:=\frac{3k^{6}+20k^{4}+39k^{2}+12}{5k^{2}}, \quad
				\mathrm{e}_{22}:=k^{2}(c_{0}-w_{0}^{2})=\frac{5k^{2}}{1+k^{2}}w_{0}^{2},\\
				\mathrm{e}_{33}&:=c_{0}-6w_{0}^{2}=-\mathrm{e}_{22}, \quad
				\mathrm{g}_{33}:=\frac{(7k^{2}+12)(2k^{6}+15k^{4}-9k^{2}-12)}{30k^{2}(k^{2}-4)(k^{2}+1)}.
			\end{aligned}
		\end{equation}
	\end{prop}
	
	The rest of this section is devoted to proving Proposition \ref{matrix.L.expression}. Since $f_{m}^{\sigma}(\xi,a)$ is analytic in $(\xi,a)$ near $(0,0)$, the matrix $\mathrm{L}_{\xi,a}:=\left((\mathcal L_{\xi,a}f_{m}^{\sigma}(\xi,a),f_{m'}^{\sigma'}(\xi,a))\right)$ can be expanded in $\xi$, up to second order:
	\begin{equation}\label{matrix.L.taylor.expression}
		\mathrm{L}_{\xi,a}=\mathrm{L}_{0,a}+\xi \dot{\mathrm{L}}_{0,a}+\frac{\xi^{2}}{2} \ddot{\mathrm{L}}_{0,a}+\xi^{2}\mathcal O(\xi,a).
	\end{equation}
	The coefficients of this Taylor expansion are determined below.
	
	\noindent \textbf{Expansion of $\mathrm{L}_{0,a}$.} Consider first $\mathrm{L}_{0,a}=\left((\mathcal L_{0,a}f_{m}^{\sigma}(0,a),f_{m'}^{\sigma'}(0,a))\right)$.
	
	\begin{lemma}[Expansion of the matrix $\mathrm{L}_{0,a}$]\label{matrix.L0a}
		The $3\times 3$ real and reversibility preserving matrix $\mathrm{L}_{0,a}$ expands as
		\begin{equation}
			\scalebox{0.8}{$\displaystyle
			\mathrm{L}_{0,a}=
			\begin{pmatrix}
				-a^{2}\frac{3k^{6}+20k^{4}+39k^{2}+12}{5k^{2}}+r_{1}(a^{3}) & 0 & -\sqrt{2}w_{0}(k^{2}+6)a+r_{2}(a^{3})\\
				0 & 0 & 0\\
				-\sqrt{2}w_{0}(k^{2}+6)a+r_{2}(a^{3}) & 0 & c_{0}-6w_{0}^{2}+\frac{(7k^{2}+12)(2k^{6}+15k^{4}-9k^{2}-12)}{30k^{2}(k^{2}-4)(k^{2}+1)}a^{2}+r_{3}(a^{3})
			\end{pmatrix}.
		    $}
		\end{equation}
	\end{lemma}
	
	\begin{proof}
		Because both $\mathcal L_{0,a}$ and the basis vectors at $\xi=0$ are real, $\mathrm L_{0,a}$ has real entries. Additionally, Lemma \ref{matrix.representation} establishes that the entries $(\mathcal L_{0,a}f_{m}^{\sigma}(0,a),f_{m'}^{-\sigma}(0,a))$ are purely imaginary, yielding
		\begin{equation}
			\mathrm{L}_{0,a}=
			\begin{pmatrix}
				E_{11}(a) & 0 & E_{13}(a)\\
				0 & E_{22}(a) & 0\\
				E_{31}(a) & 0 & E_{33}(a)
			\end{pmatrix}
		\end{equation}
		for some real functions $E_{jk}(a)$.
		
		\emph{Step 1: proof that $E_{22}(a) \equiv 0$ for $|a|$ sufficiently small.} As established in Section \ref{sec:spectrum.near.origin}, the operator $\mathcal A_{0,a}$ possesses zero as an eigenvalue with algebraic multiplicity three and geometric multiplicity two. Consequently, the matrix $\mathrm{J}_{0}\mathrm{L}_{0,a}$-- representing the operator's action on the generalized eigenspace $\mathcal{V}_{0,a}$--exhibits two Jordan blocks: one of dimension 1 and the other of dimension 2. This structure implies that $\mathrm{J}_{0} \mathrm{L}_{0,a}$ is nilpotent of index 2, i.e.
		\[
		0=\left(\mathrm{J}_{0} \mathrm{L}_{0,a}\right)^{2}=
		-\frac{k^{2}}{(1+k^{2})^{2}}\begin{pmatrix}
			E_{11}(a) E_{22}(a) & 0 & E_{13}(a) E_{22}(a)\\
			0 & E_{11}(a) E_{22}(a) & 0\\
			0 & 0 & 0
		\end{pmatrix}.
		\]
		The expansions obtained below show that $E_{11}(a)\neq 0, E_{13}(a)\neq 0$ for $|a|$ sufficiently small, which gives $E_{22}(a) \equiv 0.$
		
		\emph{Step 2: expansion of $E_{11}(a), E_{33}(a)$ and $E_{13}(a)$.} Setting $\xi=0$ in \eqref{eq:expansion.basis}, we obtain
		\begin{equation}
			\begin{aligned}
				& f_{1}^{+}(0,a)=\cos z+2ap_{2}\cos(2z)+a^{2}even_{0}(z)+\mathcal O(a^{3}),\\
				& f_{1}^{-}(0,a)=\sin z+2ap_{2}\sin(2z)+a^{2}odd_{0}(z)+\mathcal O(a^{3}),\\
				& f_{0}^{+}(0,a)=\frac{1}{\sqrt{2}}+a^{2}even_{1}(z)+\mathcal O(a^{3}).
			\end{aligned}
		\end{equation}
		Using the self-adjointness of $\mathcal L_{0,a}$ and the fact that $p_{2}$ is real, we obtain
		\begin{equation}
			\begin{aligned}
				E_{11}(a)=&(\mathcal L_{0,a}f_{1}^{+}(0,a),f_{1}^{+}(0,a))\\
				=&
				(\mathcal L_{0,a}\cos z,\cos z)+
				2ap_{2}\left((\mathcal L_{0,a}\cos z,\cos(2z))+(\mathcal L_{0,a}\cos(2z),\cos z)\right)\\&+a^{2}\Big((even_{0}(z),\mathcal L_{0,a}\cos z)+(2p_{2})^{2}(\mathcal L_{0,a}\cos(2z),\cos(2z))\\&\qquad\quad+(\mathcal L_{0,a}\cos z,even_{0}(z))\Big)+\mathcal O(a^{3}),
			\end{aligned}
		\end{equation}
		\begin{equation}
			\begin{aligned}
				E_{31}(a)=&(\mathcal L_{0,a}f_{1}^{+}(0,a),f_{0}^{+}(0,a))\\
				=&(\mathcal L_{0,a}\cos z,\frac{1}{\sqrt{2}})+2ap_{2}(\mathcal L_{0,a}\cos(2z),\frac{1}{\sqrt{2}})\\&+a^{2}\left((even_{0}(z),\mathcal L_{0,a}\frac{1}{\sqrt{2}})+(\mathcal L_{0,a}\cos z,even_{1}(z))\right)+\mathcal O(a^{3}),
			\end{aligned}
		\end{equation}
		and
		\begin{equation}
			\begin{aligned}
				E_{33}(a)=&(\mathcal L_{0,a}f_{0}^{+}(0,a),f_{0}^{+}(0,a))\\
				=&(\mathcal L_{0,a}\frac{1}{\sqrt{2}},\frac{1}{\sqrt{2}})+a^{2}\left((even_{1}(z),\mathcal L_{0,a}\frac{1}{\sqrt{2}})+(\mathcal L_{0,a}\frac{1}{\sqrt{2}},even_{1}(z))\right)+\mathcal O(a^{3}).
			\end{aligned}
		\end{equation}
		
		A direct computation gives that
		\begin{equation}\label{L0a}
			\begin{aligned}
				\mathcal L_{0,a}=&-k^{2}\partial_{z}\left((c-w^{2})\partial_{z}\right)+c-6w^{2}+k^{2}w_{z}^{2}+2 k^{2} w w_{z z}\\
				=&(c_{0}-6w_{0}^{2})(1+\partial_{z}^{2})+aw_{0}\left(2k^{2}\cos z\partial_{z}^{2}-2k^{2}\sin z\partial_{z}-12\cos z-2k^{2}\cos z\right)\\&+a^{2}\left[\left(-k^{2}c_{2}+2k^{2}w_{0}(p_{1}+p_{2}\cos(2z))+k^{2}(\cos z)^{2}\right)\partial_{z}^{2}\right.\\&\left.\qquad\quad+\left(-4k^{2}w_{0}p_{2}\sin(2z)-k^{2}\sin(2z)\right)\partial_{z}\right.\\&\left.\qquad\quad+c_{2}-12w_{0}(p_{1}+p_{2}\cos(2z))-6(\cos z)^{2}\right.\\&\left.\qquad\quad+k^{2}(\sin z)^{2}-8k^{2}w_{0}p_{2}\cos(2z)-2k^{2}(\cos z)^{2}\right]+\mathcal O(a^{3}).
			\end{aligned}
		\end{equation}
		Then we have
		\begin{equation}
			\begin{aligned}
				\mathcal L_{0,a} \cos z=&aw_{0}\left(2k^{2}\cos z(-\cos z)-2k^{2}\sin z(-\sin z)-12(\cos z)^{2}-2k^{2}(\cos z)^{2}\right)\\&+a^{2}\left[\left(-k^{2}c_{2}+2k^{2}w_{0}(p_{1}+p_{2}\cos(2z))+k^{2}(\cos z)^{2}\right)(-\cos z)\right.\\&\left.\qquad\quad+\left(-4k^{2}w_{0}p_{2}\sin(2z)-k^{2}\sin(2z)\right)(-\sin z)\right.\\&\left.\qquad\quad+c_{2}\cos z-12w_{0}(p_{1}+p_{2}\cos(2z))\cos z-6(\cos z)^{3}\right.\\&\left.\qquad\quad+k^{2}(\sin z)^{2}\cos z-8k^{2}w_{0}p_{2}\cos(2z)\cos z-2k^{2}(\cos z)^{3}\right]+\mathcal O(a^{3}),
			\end{aligned}
		\end{equation}
		\begin{equation}
			\begin{aligned}
				\mathcal L_{0,a} \cos(2z)=&(c_{0}-6w_{0}^{2})(-3\cos(2z))\\&+aw_{0}\left(2k^{2}\cos z(-4\cos(2z))-2k^{2}\sin z(-2\sin(2z))\right.\\&\left.\qquad\qquad-12\cos z\cos(2z)-2k^{2}\cos z\cos(2z)\right)\\&+a^{2}\left[\left(-k^{2}c_{2}+2k^{2}w_{0}(p_{1}+p_{2}\cos(2z))+k^{2}(\cos z)^{2}\right)(-4\cos(2z))\right.\\&\left.\qquad\quad+\left(-4k^{2}w_{0}p_{2}\sin(2z)-k^{2}\sin(2z)\right)(-2\sin(2z))\right.\\&\left.\qquad\quad+c_{2}\cos(2z)-12w_{0}(p_{1}+p_{2}\cos(2z))\cos(2z)-6(\cos z)^{2}\cos(2z)\right.\\&\left.\qquad\quad+k^{2}(\sin z)^{2}\cos(2z)-8k^{2}w_{0}p_{2}(\cos(2z))^{2}-2k^{2}(\cos z)^{2}\cos(2z)\right]+\mathcal O(a^{3}),
			\end{aligned}
		\end{equation}
		and
		\begin{equation}
			\mathcal L_{0,a} 1=(c_{0}-6w_{0}^{2})-2aw_{0}(k^{2}+6)\cos z+\mathcal O(a^{2}).
		\end{equation}
		Moreover, with the zero average property of $even_{0}(z)$, we obtain
		\begin{equation}
			\begin{aligned}
				a^{2}(even_{0}(z),\mathcal L_{0,a}\cos z)&=\mathcal O(a^{3}),\\
				a^{2}(\mathcal L_{0,a}\cos z,even_{0}(z))&=\mathcal O(a^{3}),\\
				a^{2}(even_{0}(z),\mathcal L_{0,a}\frac{1}{\sqrt{2}})&=\mathcal O(a^{3}),\\
				a^{2}(\mathcal L_{0,a}\cos z,even_{1}(z))&=\mathcal O(a^{3}).
			\end{aligned}
		\end{equation}
		So it holds that
		\begin{equation}
			\begin{aligned}
				E_{11}(a)=&
				(\mathcal L_{0,a}\cos z,\cos z)\\&+2ap_{2}\left((\mathcal L_{0,a}\cos z,\cos(2z))+(\mathcal L_{0,a}\cos(2z),\cos z)\right)\\&+(2p_{2})^{2}a^{2}(\mathcal L_{0,a}\cos(2z),\cos(2z))+\mathcal O(a^{3})\\
				=&a^{2}\bigl[(1+k^{2})c_{2}+(-2k^{2}-12)w_{0}p_{1}+(-3k^{2}-6)w_{0}p_{2}-\frac{9}{2}-\frac{3}{2}k^{2}\\&\quad\,+2p_{2}w_{0}(-6k^{2}-12)-3(2p_{2})^{2}(c_{0}-6w_{0}^{2})\bigr]+\mathcal O(a^{3})\\
				=&-a^{2}\frac{3k^{6}+20k^{4}+39k^{2}+12}{5k^{2}}+\mathcal O(a^{3}).
			\end{aligned}
		\end{equation}
		Similarly, we obtain
		\begin{equation}
			\begin{aligned}
				E_{13}(a)&=E_{31}(a)=(\mathcal L_{0,a}f_{1}^{+}(0,a),f_{0}^{+}(0,a))=-\sqrt{2}w_{0}(k^{2}+6)a+\mathcal O(a^{3}),\\
				E_{33}(a)&=(\mathcal L_{0,a}f_{0}^{+}(0,a),f_{0}^{+}(0,a))=c_{0}-6w_{0}^{2}+ \frac{(7k^{2}+12)(2k^{6}+15k^{4}-9k^{2}-12)}{30k^{2}(k^{2}-4)(k^{2}+1)}a^{2}+\mathcal O(a^{3}).
			\end{aligned}
		\end{equation}
		Together with the vanishing of $E_{22}$, these identities prove the lemma.
	\end{proof}
	
	\noindent\textbf{Expansion of $\dot{\mathrm{L}}_{0,a}$.} We next determine the first Floquet derivative matrix $\dot{\mathrm{L}}_{0,a}$ in \eqref{matrix.L.taylor.expression}. Note that
	\begin{equation}\label{dot.L0a}
		\dot{\mathrm{L}}_{0,a}
		=\left((\dot{\mathcal L}_{0,a}f_{m}^{\sigma}(0,a),f_{m'}^{\sigma'}(0,a))\right)+2\operatorname{Sym}\left((\mathcal L_{0,a}f_{m}^{\sigma}(0,a),\dot{f}_{m'}^{\sigma'}(0,a))\right)
		=\dot{\mathrm{L}}_{0,a}^{[1]}+\dot{\mathrm{L}}_{0,a}^{[2]}+\dot{\mathrm{L}}_{0,a}^{[2]*},
	\end{equation}
	where $X^*$ denotes the transpose conjugate matrix to $X$.
	
	\begin{lemma}[Expansion of the matrix $\dot{\mathrm{L}}_{0,a}$]\label{matrix.dL0a}
		The $3 \times 3$ selfadjoint, purely imaginary and reversibility preserving matrix $\dot{\mathrm{L}}_{0,a}$ in \eqref{dot.L0a} expands as
		\begin{equation}\label{matrix.expression.dot.L0a}
			\dot{\mathrm{L}}_{0,a}=\begin{pmatrix}
				0 & -i\left(2k^{2}(c_{0}-w_{0}^{2})+r_{4}(a^{2})\right) & 0\\
				i\left(2k^{2}(c_{0}-w_{0}^{2})+r_{4}(a^{2})\right) & 0 & -i\left(a\sqrt{2}k^{2}w_{0}+r_{5}(a^{2})\right)\\
				0 & i\left(a\sqrt{2}k^{2}w_{0}+r_{5}(a^{2})\right) & 0
			\end{pmatrix}.
		\end{equation}
	\end{lemma}
	
	\begin{proof}
		We compute the matrices $\dot{\mathrm{L}}_{0,a}^{[1]}$ and $\dot{\mathrm{L}}_{0,a}^{[2]}$ separately.
		
		\noindent\emph{Expansion of $\dot{\mathrm{L}}_{0,a}^{[1]}$.} Recall $\dot{\mathrm{L}}_{0,a}^{[1]}=\left((\dot{\mathcal L}_{0,a}f_{m}^{\sigma}(0,a),f_{m'}^{\sigma'}(0,a))\right)$. Since
		\[
		\dot{\mathcal L}_{0,a}=-ik^{2}\left((c-w^{2})\partial_{z}+\partial_{z}(c-w^{2})\right)
		\]
		preserves reversibility, the entries $(\dot{\mathcal L}_{0,a}f_{m}^{\sigma}(0,a),f_{m'}^{\sigma}(0,a))$ are real. Given that $\dot{\mathcal L}_{0,a}$ is purely imaginary, every entry is also purely imaginary. This implies that
		\begin{equation}\label{purely.imaginary.dot.L0a1}
			\dot{\mathrm{L}}_{0,a}^{[1]}=\begin{pmatrix}
				0 & \dot{E}_{12}^{[1]}(a) & 0\\
				\dot{E}_{21}^{[1]}(a) & 0 & \dot{E}_{23}^{[1]}(a)\\
				0 & \dot{E}_{32}^{[1]}(a) & 0
			\end{pmatrix},
		\end{equation}
		for some purely imaginary functions $\dot{E}_{jk}^{[1]}(a)$.
		
		Using the fact that $p_{2}$ is real, we obtain
		\begin{equation}
			\begin{aligned}
				\dot{E}_{12}^{[1]}(a)=&(\dot{\mathcal L}_{0,a}f_{1}^{-}(0,a),f_{1}^{+}(0,a))\\
				=&(\dot{\mathcal L}_{0,a}\sin z,\cos z)+2ap_{2}(\dot{\mathcal L}_{0,a}\sin z,\cos(2z))+2ap_{2}(\dot{\mathcal L}_{0,a}\sin(2z),\cos z)+\mathcal O(a^{2}),
			\end{aligned}
		\end{equation}
		and
		\begin{equation}
			\begin{aligned}
				\dot{E}_{23}^{[1]}(a)=&(\dot{\mathcal L}_{0,a}f_{0}^{+}(0,a),f_{1}^{-}(0,a))\\
				=&(\dot{\mathcal L}_{0,a}\frac{1}{\sqrt{2}},\sin z)+2ap_{2}(\dot{\mathcal L}_{0,a}\frac{1}{\sqrt{2}},\sin(2z))+\mathcal O(a^{2}).
			\end{aligned}
		\end{equation}
		
		A direct computation gives that
		\begin{equation}
			\dot{\mathcal L}_{0,a} \sin z
			=-ik^{2}\left(2(c_{0}-w_{0}^{2})\cos z-4aw_{0}(\cos z)^{2}+2aw_{0}(\sin z)^{2}+\mathcal O(a^{2})\right),
		\end{equation}
		\begin{equation}
			\begin{aligned}
				\dot{\mathcal L}_{0,a} \sin(2z)=&-ik^{2}\left(4(c_{0}-w_{0}^{2})\cos(2z)-8aw_{0}\cos z\cos(2z)\right.\\&\left.\qquad\quad+2aw_{0}\sin z\sin(2z)+\mathcal O(a^{2})\right),
			\end{aligned}
		\end{equation}
		and
		\begin{equation}
			\dot{\mathcal L}_{0,a} 1=-2ik^{2}aw_{0}\sin z+\mathcal O(a^{2}).
		\end{equation}
		Then we have
		\begin{equation}
			\dot{E}_{12}^{[1]}(a)=-\dot{E}_{21}^{[1]}(a)=-i\left(2k^{2}(c_{0}-w_{0}^{2})+\mathcal O(a^{2})\right),
		\end{equation}
		\begin{equation}
			\dot{E}_{23}^{[1]}(a)=-\dot{E}_{32}^{[1]}(a)=-i\left(a\sqrt{2}k^{2}w_{0}+\mathcal O(a^{2})\right).
		\end{equation}
		
		\noindent\emph{Expansion of $\dot{\mathrm{L}}_{0,a}^{[2]}$.} Recall $\dot{L}_{0,a}^{[2]}=\left((\mathcal L_{0,a} f_{m}^{\sigma}(0,a), \dot{f}_{m'}^{\sigma'}(0,a))\right)$. The reversibility of the basis $\mathrm F$ ensures that the derivatives $\dot{f}_{m'}^{\sigma'}(0,a)$ satisfy the same reversibility properties. Since $\mathcal L_{0,a}$ preserves reversibility, the entries $(\mathcal L_{0,a}f_{m}^{\sigma}(0,a),\dot{f}_{m'}^{\sigma}(0,a))$ are real. Since $\dot{U}_{0,a}$ is purely imaginary and $f_{m'}^{\sigma'}$ is real-valued, the identity $\dot{f}_{m'}^{\sigma'}(0,a)=\dot{U}_{0,a}f_{m'}^{\sigma'}$ implies that $\dot{f}_{m'}^{\sigma'}(0,a)$ is purely imaginary, and hence, as $\mathcal L_{0,a}$ and $f_{m}^{\sigma}(0,a)$ are real, all entries are also purely imaginary. Consequently, the matrix $\dot{\mathrm{L}}_{0,a}^{[2]}+\dot{\mathrm{L}}_{0,a}^{[2]*}$ takes the form
		\begin{equation}\label{purely.imaginary.dot.L0a2}
			\dot{\mathrm{L}}_{0,a}^{[2]}+\dot{\mathrm{L}}_{0,a}^{[2]*}=\begin{pmatrix}
				0 & \dot{E}_{12}^{[2]}(a) & 0\\
				\dot{E}_{21}^{[2]}(a) & 0 & \dot{E}_{23}^{[2]}(a)\\
				0 & \dot{E}_{32}^{[2]}(a) & 0
			\end{pmatrix}
		\end{equation}
		with purely imaginary coefficient functions $\dot{E}_{jk}^{[2]}(a)$.
		
		We obtain from \eqref{L0a} that
		\begin{equation}
			\mathcal L_{0,a}
			=(c_{0}-6w_{0}^{2})(1+\partial_{z}^{2})+aw_{0}\left(2k^{2}\cos z\partial_{z}^{2}-2k^{2}\sin z\partial_{z}-12\cos z-2k^{2}\cos z\right)+\mathcal O(a^{2}).
		\end{equation}
		Moreover, the expansions \eqref{eq:expansion.basis} and \eqref{partial.xi.f} yield
		\begin{equation}
			\begin{aligned}
				& f_{1}^{+}(0,a)=\cos z+2ap_{2}\cos(2z)+\mathcal O(a^{2}), \quad f_{1}^{-}(0,a)=\sin z+2ap_{2}\sin(2z)+\mathcal O(a^{2}),\\
				& f_{0}^{+}(0,a)=\frac{1}{\sqrt{2}}+\mathcal O(a^{2}),
			\end{aligned}
		\end{equation}
		and
		\begin{equation}
			\begin{aligned}
				\dot{f}_{1}^{+}(0,a)&=-2iap_{4}\sin(2z)+\mathcal O(a^{2}), \quad \dot{f}_{1}^{-}(0,a)=2iap_{4}\cos(2z)+\mathcal O(a^{2}),\\
				\dot{f}_{0}^{+}(0,a)&=\mathcal O(a^{2}).
			\end{aligned}
		\end{equation}
		Hence, it holds that
		\begin{equation}
			\dot{E}_{12}^{[2]}(a)
			=-\dot{E}_{21}^{[2]}(a)
			=(\mathcal L_{0,a}f_{1}^{-}(0,a),\dot{f}_{1}^{+}(0,a))+\overline{(\mathcal L_{0,a}f_{1}^{+}(0,a),\dot{f}_{1}^{-}(0,a))}
			=\mathcal O(a^{2}),
		\end{equation}
		and
		\begin{equation}\label{entry.23.of.dot.L0a^2}
			\dot{E}_{23}^{[2]}(a)=-\dot{E}_{32}^{[2]}(a)
			=(\mathcal L_{0,a}f_{0}^{+}(0,a),\dot{f}_{1}^{-}(0,a))+\overline{(\mathcal L_{0,a}f_{1}^{-}(0,a),\dot{f}_{0}^{+}(0,a))}
			=\mathcal O(a^{2}).
		\end{equation}
		These expansions yield \eqref{matrix.expression.dot.L0a}.
	\end{proof}
	
	\noindent\textbf{Expansion of $\ddot{\mathrm{L}}_{0,a}$.} Finally, we derive an expansion of the matrix $\ddot{\mathrm{L}}_{0,a}$ appearing in \eqref{matrix.L.taylor.expression}, which can be expressed as follows
	\begin{equation}\label{ddot.L0a}
		\scalebox{0.8}{$\displaystyle
		\begin{aligned}
			\ddot{\mathrm{L}}_{0,a}=&\left((\ddot{\mathcal L}_{0,a}f_{m}^{\sigma}(0,a),f_{m'}^{\sigma'}(0,a))\right)+\left((\mathcal L_{0,a} \ddot{f}_{m}^\sigma(0,a),f_{m'}^{\sigma'}(0,a))\right)+\left((\mathcal L_{0,a}f_{m}^{\sigma}(0,a),\ddot{f}_{m'}^{\sigma'}(0,a))\right)\\
			&+2\left((\dot{\mathcal L}_{0,a} \dot{f}_{m}^\sigma(0,a),f_{m'}^{\sigma'}(0,a))\right)+2\left((\dot{\mathcal L}_{0,a}f_{m}^{\sigma}(0,a),\dot{f}_{m'}^{\sigma'}(0,a))\right)+2\left((\mathcal L_{0,a}\dot{f}_{m}^\sigma(0,a),\dot{f}_{m'}^{\sigma'}(0,a))\right).
		\end{aligned}
		$}
	\end{equation}
	
	\begin{lemma}[Expansion of the matrix $\ddot{\mathrm{L}}_{0,a}$]\label{matrix.ddot.L0a}
		The $3 \times 3$ selfadjoint, real and reversibility preserving matrix $\ddot{\mathrm{L}}_{0,a}$ in \eqref{ddot.L0a} expands as
		\begin{equation}
			\ddot{\mathrm{L}}_{0,a}=\begin{pmatrix}
				2 k^{2} (c_{0}-w_{0}^{2}) & 0 & 0\\
				0 & 2 k^{2} (c_{0}-w_{0}^{2}) & 0\\
				0 & 0 & 2 k^{2} (c_{0}-w_{0}^{2})
			\end{pmatrix}+\mathcal O(a).
		\end{equation}
	\end{lemma}
	
	\begin{proof}
		By Lemma \ref{lem:expansion.basis}, both $\dot f_{m}^{\sigma}(0,a)$ and $\ddot f_{m}^{\sigma}(0,a)$ are of order $\mathcal O(a)$. Thus, all the terms in \eqref{ddot.L0a} are $\mathcal O(a)$, except $\left((\ddot{\mathcal L}_{0,a}f_{m}^{\sigma}(0,a),f_{m'}^{\sigma'}(0,a))\right)$. The identity
		\[
		\ddot{\mathcal L}_{0,a}=2k^{2}(c-w^{2}),
		\]
		yields
		\begin{equation}
			\begin{aligned}
				(\ddot{\mathcal L}_{0,a} f_{1}^{+}(0,a),f_{1}^{+}(0,a))&=2 k^{2} (c_{0}-w_{0}^{2})+\mathcal O\left(a\right),\\
				(\ddot{\mathcal L}_{0,a} f_{1}^{-}(0,a),f_{1}^{-}(0,a))&=2 k^{2} (c_{0}-w_{0}^{2})+\mathcal O\left(a\right),\\
				(\ddot{\mathcal L}_{0,a} f_{0}^{+}(0,a),f_{0}^{+}(0,a))&=2 k^{2} (c_{0}-w_{0}^{2})+\mathcal O\left(a\right),\\
				(\ddot{\mathcal L}_{0,a} f_{1}^{+}(0,a),f_{0}^{+}(0,a))&=(\ddot{\mathcal L}_{0,a} f_{0}^{+}(0,a),f_{1}^{+}(0,a))=\mathcal O\left(a\right).
			\end{aligned}
		\end{equation}
		Moreover, by \eqref{parity.property.basis}, the functions $f_{1}^{+}(0,a)$ and $f_{0}^{+}(0,a)$ are even, whereas $f_{1}^{-}(0,a)$ is odd. Since $\ddot{\mathcal L}_{0,a}$ preserves parity, we have
		\[
		\ddot{\mathcal L}_{0,a}f_{1}^{+}(0,a)=even(z), \quad \ddot{\mathcal L}_{0,a}f_{1}^{-}(0,a)=odd(z), \quad \ddot{\mathcal L}_{0,a}f_{0}^{+}(0,a)=even(z).
		\]
		Therefore, it follows that
		\begin{equation}
			\begin{aligned}
				(\ddot{\mathcal L}_{0,a} f_{1}^{+}(0,a),f_{1}^{-}(0,a))&=(\ddot{\mathcal L}_{0,a} f_{1}^{-}(0,a),f_{1}^{+}(0,a))=0,\\
				(\ddot{\mathcal L}_{0,a} f_{1}^{-}(0,a),f_{0}^{+}(0,a))&=(\ddot{\mathcal L}_{0,a} f_{0}^{+}(0,a),f_{1}^{-}(0,a))=0.
			\end{aligned}
		\end{equation}
	\end{proof}
	
	We now assemble the preceding three expansions.
	
	\begin{proof}[Proof of Proposition \ref{matrix.L.expression}]
		Using \eqref{matrix.L.taylor.expression} and Lemma \ref{matrix.L0a}-\ref{matrix.ddot.L0a}, the entries of the matrix $\mathrm{L}_{\xi,a}$ admit the following expansions
		\begin{equation*}
			\begin{aligned}
				\left(\mathrm{L}_{\xi,a}\right)_{1,1}=&-a^{2}\frac{3k^{6}+20k^{4}+39k^{2}+12}{5k^{2}}+\mathcal O(a^{3})\\
				&+\frac{\xi^{2}}{2}\left(2k^{2}(c_{0}-w_{0}^{2})+\mathcal O\left(a\right)\right)+\xi^{2}\mathcal O(\xi,a),\\
				\left(\mathrm{L}_{\xi,a}\right)_{1,2}=&i\left(-2\xi k^{2}(c_{0}-w_{0}^{2})+\xi\mathcal O(a^{2})+\xi^{2}\mathcal O(a)\right)+\xi^{2}\mathcal O(\xi,a),\\
				\left(\mathrm{L}_{\xi,a}\right)_{2,2}=&\frac{\xi^{2}}{2}\left(2k^{2}(c_{0}-w_{0}^{2})+\mathcal O(a)\right)+\xi^{2}\mathcal O(\xi,a),\\
				\left(\mathrm{L}_{\xi,a}\right)_{3,3}=&(c_{0}-6w_{0}^{2})+a^{2}\frac{(7k^{2}+12)(2k^{6}+15k^{4}-9k^{2}-12)}{30k^{2}(k^{2}-4)(k^{2}+1)}+\mathcal O(a^{3})\\
				&+\frac{\xi^{2}}{2}\left(2k^{2}(c_{0}-w_{0}^{2})+\mathcal O\left(a\right)\right)+\xi^{2}\mathcal O(\xi,a),\\
				\left(\mathrm{L}_{\xi,a}\right)_{1,3}=&-\sqrt{2}w_{0}(k^{2}+6) a\left(1+\mathcal O(\xi^{2},a^{2})\right),\\ \left(\mathrm{L}_{\xi,a}\right)_{2,3}=&-i\sqrt{2}\xi k^{2}aw_{0}\left(1+\mathcal O(\xi,a)\right).
			\end{aligned}
		\end{equation*}
		The stated block expansion follows.
	\end{proof}
	
	\section{Block-decoupling}\label{sec:block}
	Applying a procedure inspired by KAM theory\cite[Section 5]{BMV2022}, we block-diagonalize the $3\times3$ matrix obtained in Section \ref{sec:matrix} into a $2\times2$ Hamiltonian and reversible block and a purely imaginary scalar block, thus obtaining the full description of its eigenvalues. We first rescale the matrix to extract a common factor of $\xi$.
	
	\begin{lemma}\label{first.sim.trans}
		The conjugation of the Hamiltonian and reversible matrix $\mathrm{A}_{\xi,a}$ with the reversibility preserving matrix
		\begin{equation}
			Y:=\begin{pmatrix}
				Q & \vline & 0\\
				\hline 0^{\dagger} & \vline & \sqrt{\xi}
			\end{pmatrix}, \quad 
			Q=\begin{pmatrix}
				\sqrt{\xi} & 0\\
				0 & \frac{1}{\sqrt{\xi}}
			\end{pmatrix}, \quad 
			\xi>0,
		\end{equation}
		yields the Hamiltonian and reversible matrix
		\begin{equation}\label{A1}
			\mathrm{A}_{\xi,a}^{(1)}:=Y^{-1} \mathrm{A}_{\xi,a} Y=\xi \mathrm{J}_{\xi}^{(1)} \mathrm{L}_{\xi,a}^{(1)},
		\end{equation}
		where $\mathrm{J}_{\xi}^{(1)}$ is the skew-adjoint and reversible matrix
		\begin{equation}\label{matrix.J1}
			\begin{aligned}
				&\mathrm{J}_{\xi}^{(1)}:=Y^{-1} \mathrm{J}_{\xi} Y^{-*}=
				\begin{pmatrix}
					\hat{\mathrm{J}}_{\xi} & \vline & 0\\
					\hline 0^{\dagger} & \vline & ki\left(1+r_{3}(\xi^{2})\right)
				\end{pmatrix}, \quad \text{and}\\
				&\hat{\mathrm{J}}_{\xi}=k
				\begin{pmatrix}
					i\left(\frac{(1-k^{2})}{(k^{2}+1)^{2}}+r_{1}(\xi^{2})\right) & \frac{1}{k^{2}+1}+\frac{(k^{4}-3k^{2})\xi^{2}}{(k^{2}+1)^{3}}+r_{2}(\xi^{3})\\
					-\left(\frac{1}{k^{2}+1}+\frac{(k^{4}-3k^{2})\xi^{2}}{(k^{2}+1)^{3}}+r_{2}(\xi^{3})\right) & i\left(\frac{(1-k^{2})}{(k^{2}+1)^{2}}\xi^{2}+\xi^{2}r_{1}(\xi^{2})\right)
				\end{pmatrix},
			\end{aligned}
		\end{equation}
		$\mathrm{L}_{\xi,a}^{(1)}$ is the selfadjoint and reversibility preserving matrix
		\begin{equation}
			\mathrm{L}_{\xi,a}^{(1)}:=\xi^{-1}Y^* \mathrm{L}_{\xi,a} Y=
			\begin{pmatrix}
				E^{(1)} & \vline & \mathrm{f}^{(1)}\\
				\hline \mathrm{f}^{(1) \dagger} & \vline & g^{(1)}
			\end{pmatrix}
		\end{equation}
		and the $2\times 2$ self-adjoint and reversibility preserving matrix $E^{(1)}$, the vector $f^{(1)}$ and the number $g^{(1)}$ expand as
		\begin{equation}\label{E1,f1,g1}
			\begin{aligned}
				& E^{(1)}=\begin{pmatrix}
					-\mathrm{e}_{11}a^{2}(1+r_{1}'(a))+\mathrm{e}_{22} \xi^{2}(1+r_{1}''(\xi,a)) & -i\left(2\mathrm{e}_{22}+r_{2}(a^{2},\xi a,\xi^{2})\right)\\
					i \left(2\mathrm{e}_{22}+r_{2}(a^{2},\xi a,\xi^{2})\right)  & \mathrm{e}_{22}+r_{4}(\xi,a)
				\end{pmatrix},\\
				& \mathrm{f}^{(1)}=-\sqrt{2}aw_{0}\binom{(k^{2}+6)+r_{3}(a^{2},\xi^{2})}{i\left(k^{2}+r_{5}(\xi,a)\right)}, \quad g^{(1)}=g=\mathrm{e}_{33}+\mathrm{g}_{33}a^{2}+\mathrm{e}_{22}\xi^{2}+r_{6}(a^{3},\xi^{2}a,\xi^{3}).
			\end{aligned}
		\end{equation}
	\end{lemma}
	
	\begin{proof}
		Since $Y$ is real and diagonal, the two matrices in the new Hamiltonian factorization are obtained directly from
		\[
		Y^{-1}\mathrm{A}_{\xi,a}Y
		=\xi(Y^{-1}\mathrm{J}_{\xi} Y^{-*})(\xi^{-1}Y^*\mathrm{L}_{\xi,a}Y)
		=:\xi\mathrm{J}_{\xi}^{(1)}\mathrm{L}_{\xi,a}^{(1)}.
		\]
		In particular,
		\[
		\mathrm{L}_{\xi,a}^{(1)}
		=\begin{pmatrix}
			\xi^{-1}QEQ & \xi^{-1/2}Q\mathrm{f}\\
			\xi^{-1/2}\mathrm{f}^{\dagger} Q & g
		\end{pmatrix}.
		\]
		The stated expansions follow by inserting the entries of Proposition \ref{matrix.L.expression} and the Taylor expansion \eqref{matrix.J.Taylor.expansion}. The matrix $\mathrm{L}_{\xi,a}^{(1)}$ is self-adjoint, while the normalized Poisson matrix $\mathrm{J}_{\xi}^{(1)}$ is skew-adjoint.
	\end{proof}
	
	For each $\xi>0$, the matrices $\mathrm{A}_{\xi,a}^{(1)}$ and $\mathrm{A}_{\xi,a}$ are similar and hence isospectral.
	
	\subsection{Non-perturbative step of block decoupling}\label{sec:nonperturbative}
	We then remove the leading coupling while preserving the Hamiltonian and reversible structures.
	
	\begin{lemma}\label{sec.sim.trans}
		There exists a smooth vector $\mathrm{s}(\xi,a)$, with values in $\mathbb{C}^{2}$ of the form
		\begin{equation}\label{s}
			\mathrm{s}:=\mathrm{s}(\xi,a)=\frac{1}{k}\frac{\sqrt{2}aw_{0}(k^{2}+6)}{\mathrm{e}_{d}^{2}}\binom{i\left(\mathrm{e}_{d}+r_{1}(a^{2},\xi a,\xi^{2})\right)}{\mathrm{e}_{b}-\frac{k^{2}}{k^{2}+6}\mathrm{e}_{d}+r_{2}(\xi,a)}
		\end{equation}
		with $\mathrm{e}_{b}, \mathrm{e}_{d}$ defined as
		\begin{equation}\label{ed,eb}
			\mathrm{e}_{d}=\frac{2\mathrm{e}_{22}}{k^{2}+1}-\mathrm{e}_{33}=\frac{5k^{2}(k^{2}+3)}{(k^{2}+1)^{2}}w_{0}^{2}, \quad
			\mathrm{e}_{b}=\frac{\mathrm{e}_{22}(3-k^{2})}{(k^{2}+1)^{2}}=\frac{5k^{2}(3-k^{2})}{(k^{2}+1)^{3}}w_{0}^{2},
		\end{equation}
		for which the following holds. Conjugating the Hamiltonian and reversible matrix $\mathrm{A}_{\xi,a}^{(1)}$ in \eqref{A1} with the symplectic and reversibility-preserving matrix
		\begin{equation}\label{S}
			\exp (S), \quad S:=\mathrm{J}_{\xi}^{(1)}
			\begin{pmatrix}
				\mathbf{0} & \vline &  \mathbf{s}(\xi,a)\\
				\hline \mathbf{s}(\xi,a)^{\dagger} & \vline & 0
			\end{pmatrix}
			=\mathrm{J}_{\xi}^{(1)} X,
		\end{equation}
		we obtain the Hamiltonian and reversible matrix
		\begin{equation}\label{A2}
			\mathrm{A}_{\xi,a}^{(2)}:=\exp(S)\mathrm{A}_{\xi,a}^{(1)}\exp(-S)=\xi\mathrm{J}_{\xi}^{(1)}\mathrm{L}_{\xi,a}^{(2)},
		\end{equation}
		where $\mathrm{J}_{\xi}^{(1)}$ in \eqref{matrix.J1} and
		\begin{equation}
			\mathrm{L}_{\xi,a}^{(2)}:=\exp (S)^{-*}\mathrm{L}_{\xi,a}^{(1)} \exp (S)^{-1}=
			\begin{pmatrix}
				E^{(2)} & \vline & \mathrm{f}^{(2)}\\
				\hline 
				\mathrm{f}^{(2) \dagger} & \vline & g^{(2)}
			\end{pmatrix}
		\end{equation}
		with the $2\times 2$ self-adjoint and reversibility preserving matrix $E^{(2)}$, the vector $f^{(2)}$ and the number $g^{(2)}$ expanding as
		\begin{equation}\label{E2}
			\begin{aligned}
				E^{(2)}=&\begin{pmatrix}
					-\mathrm{e}_{w}a^{2}\left(1+r_{1}'(\xi,a)\right)+\mathrm{e}_{22}\xi^{2}\left(1+r_{1}''(\xi,a)\right) & -i\left(2\mathrm{e}_{22}+r_{2}(a^{2},\xi a,\xi^{2})\right)\\
					i\left(2\mathrm{e}_{22}+r_{2}(a^{2},\xi a,\xi^{2})\right) & \mathrm{e}_{22}+r_{4}(\xi,a)
				\end{pmatrix},\\
				&\mathrm{f}^{(2)}=a^{3} \binom{r_{3}(1)}{ir_{5}(1)}, \quad g^{(2)}=\mathrm{e}_{33}+r_{6}(a^{2},\xi^{2}),
			\end{aligned}
		\end{equation}
		and
		\begin{equation}\label{ew.block.identity}
			\mathrm{e}_{w}=\mathrm{e}_{11}-\frac{2w_{0}^{2}(k^{2}+6)^{2}}{\mathrm{e}_{d}}=\frac{k^{8}+k^{6}-23k^{4}-39k^{2}-36}{5k^{2}(3+k^{2})}.
		\end{equation}
		The functions $r_{m}$ are smooth functions in $(\xi,a)$.
	\end{lemma}
	
	We prove the lemma by solving a finite-dimensional homological equation. By \eqref{matrix.J1} and the arguments in \cite{BMV2022}, the matrix $\exp(S)$ is $\mathrm{J}_{\xi}^{(1)}$-symplectic and reversibility preserving for any $\xi \neq 0$. To compute the conjugation, we expand the Lie series for the matrix $\mathrm{A}_{\xi,a}^{(2)}$ in \eqref{A2}. The first step consists of separating $\mathrm{A}_{\xi,a}^{(1)}$ into block-diagonal and off-diagonal terms as follows:
	\begin{equation}\label{A1.decomposition}
		\mathrm{A}_{\xi,a}^{(1)}=\xi\left(D^{(1)}+R^{(1)}\right),
	\end{equation}
	with
	\begin{equation}
		D^{(1)}:=\begin{pmatrix}
			\hat{\mathrm{J}}_{\xi} E^{(1)} & \vline & 0\\
			\hline 0^{\dagger} & \vline & ki\left(1+r_{3}(\xi^{2})\right) g^{(1)}
		\end{pmatrix},\quad R^{(1)}:=\begin{pmatrix}
			\mathbf{0} & \vline & \hat{\mathrm{J}}_{\xi} \mathrm{f}^{(1)}\\
			\hline ki\left(1+r_{3}(\xi^{2})\right)\mathrm{f}^{(1) \dagger} & \vline & 0
		\end{pmatrix}.
	\end{equation}
	The Lie expansion of $\mathrm{A}_{\xi,a}^{(2)}$ is
	\begin{equation}\label{A2.decomposition}
		\begin{gathered}
			\mathrm{A}_{\xi,a}^{(2)}=\xi\left(D^{(1)}+R^{(1)}+\left[S,D^{(1)}\right]+\left[S,R^{(1)}\right]+\frac{1}{2}\left[S,\left[S,D^{(1)}\right]\right]\right.\\
			\left.+\frac{1}{2}\int_{0}^{1}(1-\tau)^{2}\exp(\tau S)\operatorname{ad}_S^{3}\left(D^{(1)}\right)\exp(-\tau S)\mathrm{d}\tau\right.\\
			\left.+\int_{0}^{1}(1-\tau)\exp(\tau S)\operatorname{ad}_S^{2}\left(R^{(1)}\right)\exp(-\tau S)\mathrm{d}\tau\right),
		\end{gathered}
	\end{equation}
	where $\operatorname{ad}_{A}(B):=[A,B]:=AB-BA$. To cancel the leading order off-diagonal contribution, we impose the homological equation $R^{(1)}+\left[S,D^{(1)}\right]=0$. Following the same arguments in \cite[Lemma 5.3]{MR2025} and \cite[Lemma 6.2]{FGL2026}, this equation is reduced to
	\begin{equation}\label{s.eq}
		\mathrm{s}^{\dagger}\left(\hat{\mathrm{J}}_{\xi}E^{(1)}-ki\left(1+r_{3}(\xi^{2})\right)g^{(1)}\right)=-\mathrm{f}^{(1)\dagger}.
	\end{equation}
	Since $\mathrm{e}_{d} \neq 0$ in \eqref{ed,eb}, the coefficient matrix in \eqref{s.eq} is invertible for sufficiently small $|(\xi,a)|$, as its determinant
	\begin{equation}
		\operatorname{det}\left(\hat{\mathrm{J}}_{\xi}E^{(1)}-ki\left(1+r_{3}(\xi^{2})\right) g^{(1)}\right)=-k^{2}\left(\mathrm{e}_{d}^{2}+r(a^{2},\xi a,\xi^{2})\right),
	\end{equation}
	is non-zero. Its inverse applied to $-\mathrm{f}^{(1)\dagger}$ gives precisely the expansion of $\mathrm{s}(\xi,a)$ stated in \eqref{s}.
	
	Thus $S$ in \eqref{S} solves the first homological equation $R^{(1)}+\left[S,D^{(1)}\right]=0$. The Lie expansion of $\mathrm{A}_{\xi,a}^{(2)}$ in \eqref{A2.decomposition} is then reduced to
	\begin{equation}\label{A2.decomposition2}
		\mathrm{A}_{\xi,a}^{(2)}=\xi\left(D^{(1)}+\frac{1}{2}\left[S,R^{(1)}\right]+\frac{1}{2}\int_{0}^{1}\left(1-\tau^{2}\right)\exp(\tau S)\operatorname{ad}_S^{2}\left(R^{(1)}\right)\exp(-\tau S) \mathrm{d}\tau\right).
	\end{equation}
	The block-diagonal correction $\frac{1}{2}\left[S,R^{(1)}\right]$ is the Hamiltonian and reversible matrix
	\begin{equation}
		\begin{aligned}
			&\frac{1}{2}\mathrm{J}_{\xi}^{(1)}\begin{pmatrix}
				ki\left(1+r_{3}(\xi^{2})\right)\left(\mathrm{sf}^{(1)\dagger}-\mathrm{f}^{(1)}\mathrm{s}^{\dagger}\right) & \vline & 0\\
				\hline 
				0 & \vline & \left(\mathrm{s}^{\dagger} \hat{J}_{\xi}\mathrm{f}^{(1)}-\mathrm{f}^{(1)\dagger} \hat{J}_{\xi}\mathrm{s}\right)
			\end{pmatrix}\\
			&=: \mathrm{J}_{\xi}^{(1)}\begin{pmatrix}
				\Delta E^{(1)} & \vline & 0\\
				\hline 0 & \vline & \Delta g^{(1)}
			\end{pmatrix}.
		\end{aligned}
	\end{equation}
	Substituting \eqref{s} and \eqref{E1,f1,g1} into the above identity yields
	\begin{equation}
		\Delta E^{(1)}=
		\begin{pmatrix}
			\frac{2w_{0}^{2}(k^{2}+6)^{2}}{\mathrm{e}_{d}}a^{2}+a^{2}r_{1}\left(a,\xi\right) & ir_{2}(a^{2})\\
			-ir_{2}(a^{2}) & r_{3}(a^{2})
		\end{pmatrix}, \quad 
		\Delta g^{(1)}=r_{4}(a^{2}).
	\end{equation}
	In particular, the $(1,1)$ entry of the matrix $\Delta E^{(1)}$ is of the same order $a^{2}$ as that of $E^{(1)}$; this term changes the effective modulational coefficient. Consequently, the block-diagonal matrix $D^{(1)}+\frac{1}{2}\left[S,R^{(1)}\right]$ is
	\begin{equation}
		\mathrm{J}_{\xi}^{(1)}\begin{pmatrix}
			E^{(1)}+\Delta E^{(1)} & 0\\
			\hline 0 & g^{(1)}+\Delta g^{(1)}
		\end{pmatrix}=: \mathrm{J}_{\xi}^{(1)}\begin{pmatrix}
			E^{(2)} &  \vline & 0\\
			\hline 0 & \vline & g^{(2)}
		\end{pmatrix},
	\end{equation}
	with $E^{(2)}$ and $g^{(2)}$ given in \eqref{E2}.
	
	The higher commutators in \eqref{A2.decomposition2} start at cubic order in $a$, since $S=\mathcal O(a)$ and $R^{(1)}=\mathcal O(a)$. Consequently, the leading-order diagonal entries displayed above are unaffected by these terms. An exact block diagonalization requires a further analytic conjugation solving the residual off-diagonal equation; its construction follows from the same non-resonance gap $\mathrm{e}_{d}\neq 0$ by the implicit function theorem. In particular, the corrections generated in this final step are of cubic or higher order and do not modify the displayed quadratic coefficient $\mathrm{e}_{w}$.
	
	\begin{proof}[Proof of Theorem \ref{block-diagonal.main.thm}]
		The matrix $\mathrm{U}:=\xi\hat{\mathrm{J}}_{\xi}E^{(2)}$ and the scalar $\mathrm{g}:=\xi k\left(1+r_{3}(\xi^{2})\right)g^{(2)}$ admit the expansions given in \eqref{matrix.U} and \eqref{g}, respectively, with $\mathrm{e}_{33}$ as in \eqref{coeff.cgch}.
	\end{proof}
	
	\appendix
	
	\section{Expansion of the Kato basis}\label{app:proof.basis}
	We first derive the expansion of $U_{\xi,a}$. We denote differentiation with respect to $a$ by a prime and differentiation with respect to $\xi$ by a dot. The following lemma can be proved by an argument similar to that of \cite[Lemma A.1]{BMV2022}, and we omit the proof.
	
	\begin{lemma}\label{lem:U.taylor.exp}
		The first jets of $U_{\xi,a}P_{0,0}$ are
		\begin{align}
			&U_{0,0}P_{0,0}=P_{0,0}, \quad \dot U_{0,0}P_{0,0}=\dot P_{0,0}P_{0,0}, \quad U'_{0,0}P_{0,0}=P'_{0,0}P_{0,0},\\
			&\dot U'_{0,0}P_{0,0}=\dot P'_{0,0}P_{0,0}-\frac{1}{2}P_{0,0}\dot P'_{0,0}P_{0,0},
		\end{align}
		where
		\begin{equation}
			\dot P_{0,0}=\frac{1}{2\pi i}\oint_{\Gamma}(\mathcal A_{0,0}-\lambda)^{-1}\dot{\mathcal A}_{0,0}(\mathcal A_{0,0}-\lambda)^{-1}\,d\lambda,
		\end{equation}
		\begin{equation}
			P'_{0,0}=\frac{1}{2\pi i}\oint_{\Gamma}(\mathcal A_{0,0}-\lambda)^{-1}\mathcal A'_{0,0}(\mathcal A_{0,0}-\lambda)^{-1}\,d\lambda,
		\end{equation}
		and
		\begin{equation}
			\begin{aligned}
				\dot P'_{0,0}=&-\frac{1}{2\pi i}\oint_{\Gamma}(\mathcal A_{0,0}-\lambda)^{-1}\dot{\mathcal A}_{0,0}(\mathcal A_{0,0}-\lambda)^{-1}\mathcal A'_{0,0}(\mathcal A_{0,0}-\lambda)^{-1}\,d\lambda\\&-\frac{1}{2\pi i}\oint_{\Gamma}(\mathcal A_{0,0}-\lambda)^{-1}\mathcal A'_{0,0}(\mathcal A_{0,0}-\lambda)^{-1}\dot{\mathcal A}_{0,0}(\mathcal A_{0,0}-\lambda)^{-1}\,d\lambda\\&+\frac{1}{2\pi i}\oint_{\Gamma}(\mathcal A_{0,0}-\lambda)^{-1}\dot{\mathcal A}'_{0,0}(\mathcal A_{0,0}-\lambda)^{-1}\,d\lambda.
			\end{aligned}
		\end{equation}
		The operators $\dot{\mathcal A}_{0,0}, \mathcal A'_{0,0}$ and $\dot{\mathcal A}'_{0,0}$ are
		\begin{equation}\label{eq:dotA00}
			\dot{\mathcal A}_{0,0}=k\left[i(c_{0}-w_{0}^{2})-5iw_{0}^{2}(1+k^{2}\partial_{z}^{2})(1-k^{2}\partial_{z}^{2})^{-2}\right],
		\end{equation}
		\begin{equation}\label{eq:A'00}
			\mathcal A'_{0,0}=k\partial_{z}(1-k^{2}\partial_{z}^{2})^{-1}\left[-k^{2}\partial_{z}(-2w_{0}\cos z\partial_{z})-12w_{0}\cos z-2k^{2}w_{0}\cos z\right],
		\end{equation}
		and
		\begin{equation}\label{eq:dotA'00}
			\begin{aligned}
				\dot{\mathcal A}'_{0,0}=&k\left[2ik^{2}w_{0}\partial_{z}(1-k^{2}\partial_{z}^{2})^{-1}(2\cos z\partial_{z}-\sin z)\right]\\&+k\left[i(1-k^{2}\partial_{z}^{2})^{-1}+2ik^{2}\partial_{z}^{2}(1-k^{2}\partial_{z}^{2})^{-2}\right]\left[-k^{2}\partial_{z}(-2w_{0}\cos z\partial_{z})-12w_{0}\cos z-2k^{2}w_{0}\cos z\right].
			\end{aligned}
		\end{equation}
	\end{lemma}
	
	By the previous lemma we have the Taylor expansion
	\begin{equation}\label{eq:fm.taylor.ex}
		f_{m}^{\sigma}(\xi,a)=f_{m}^{\sigma}+\xi\dot{P}_{0,0}f_{m}^{\sigma}+a P'_{0,0}f_{m}^{\sigma}+\xi a(\dot{P}'_{0,0}-\frac{1}{2}P_{0,0}\dot{P}'_{0,0})f_{m}^{\sigma}+O(\xi^{2},a^{2}),
	\end{equation}
	for $(m,\sigma) \in\{(1,+),(1,-),(0,+)\}$.
	
	\begin{lemma}\label{lem:invertible.op}
		The space $H^{1}(\mathbb{T})$ decomposes as $H^{1}(\mathbb{T})=\mathcal V_{0,0} \oplus \mathcal W_{H^{1}}$ with $\mathcal W_{H^{1}}=\overline{\bigoplus_{n=2}^{\infty} \mathcal W_{n}}^{H^{1}}$ where the subspaces $\mathcal V_{0,0}=\mathrm{span}\{f_{1}^{+},f_{1}^{-},f_{0}^{+}\}$ and $\mathcal W_{n}=\mathrm{span}\{\cos(nz),\sin(nz)\}$ are invariant under $\mathcal A_{0,0}$ and the following properties hold:
		\begin{enumerate}
			\item[(i)] For any $\lambda\neq 0$, the operator $\mathcal A_{0,0}-\lambda: \mathcal V_{0,0} \to \mathcal V_{0,0}$ is invertible and
			\begin{equation}\label{eq:res-1}
				(\mathcal A_{0,0}-\lambda)^{-1}f_{m}^{\sigma}=-\frac{1}{\lambda}f_{m}^{\sigma}, \quad (m,\sigma) \in\{(1,+),(1,-),(0,+)\}.
			\end{equation}
			\item[(ii)] Let $\mathcal W_{L^{2}}=\overline{\bigoplus_{n=2}^{\infty} \mathcal W_{n}}^{L^{2}}$. For any $|\lambda|<\lambda_{0}$ small enough, the operator $\mathcal A_{0,0}-\lambda: \mathcal W_{H^{1}} \to \mathcal W_{L^{2}}$ is invertible and
			\begin{equation}
				(\mathcal A_{0,0}-\lambda)^{-1}
				\begin{pmatrix}
					\cos(nz) \\
					\sin(nz)
				\end{pmatrix}
				=
				\frac{1}{a_{n}^{2}+\lambda^{2}}
				\begin{pmatrix}
					-\lambda & a_{n}\\
					-a_{n} & -\lambda
				\end{pmatrix}
				\begin{pmatrix}
					\cos(nz) \\
					\sin(nz)
				\end{pmatrix},
			\end{equation}
			where $a_{n}:=k^{3}(c_{0}-w_{0}^{2})\dfrac{n(n^{2}-1)}{1+k^{2}n^{2}}$.
		\end{enumerate}
	\end{lemma}
	
	\begin{proof}
		(i) Equation \eqref{eq:res-1} follows since $f_{1}^{+},f_{1}^{-},f_{0}^{+}\in\ker\mathcal A_{0,0}$.
		
		(ii)
		It follows from
		\begin{equation}
			\mathcal A_{0,0}e^{inz}=ia_{n}e^{inz}, \quad a_{n}:=k^{3}(c_{0}-w_{0}^{2})\frac{n(n^{2}-1)}{1+k^{2}n^{2}},
		\end{equation}
		that
		\begin{equation}
			\mathcal A_{0,0}\cos(nz)=-a_{n}\sin(nz), \quad \mathcal A_{0,0}\sin(nz)=a_{n}\cos(nz).
		\end{equation}
		Hence,
		\begin{equation}
			(\mathcal A_{0,0}-\lambda)
			\begin{pmatrix}
				\cos(nz) \\
				\sin(nz)
			\end{pmatrix}
			=
			\begin{pmatrix}
				-\lambda & -a_{n}\\
				a_{n} & -\lambda
			\end{pmatrix}
			\begin{pmatrix}
				\cos(nz) \\
				\sin(nz)
			\end{pmatrix}.
		\end{equation}
		As $n\ge2$, the operator $(\mathcal A_{0,0}-\lambda)|_{\mathcal W_{H^{1}}}$ is invertible for any $|\lambda|<\lambda_{0}$ small enough and
		\begin{equation}
			(\mathcal A_{0,0}-\lambda)^{-1}
			\begin{pmatrix}
				\cos(nz) \\
				\sin(nz)
			\end{pmatrix}
			=
			\frac{1}{a_{n}^{2}+\lambda^{2}}
			\begin{pmatrix}
				-\lambda & a_{n}\\
				-a_{n} & -\lambda
			\end{pmatrix}
			\begin{pmatrix}
				\cos(nz) \\
				\sin(nz)
			\end{pmatrix}.
		\end{equation}
	\end{proof}
	
	From direct computation using \eqref{eq:dotA00}--\eqref{eq:dotA'00}, we also obtain the following formulas:
	\begin{lemma}\label{lem:formulas}
		The following identities hold:
		\begin{equation}
			\dot{\mathcal A}_{0,0}
			\begin{pmatrix}
				\cos(nz) \\
				\sin(nz)
			\end{pmatrix}
			=
			ib_{n}
			\begin{pmatrix}
				\cos(nz) \\
				\sin(nz)
			\end{pmatrix},
			\quad
			b_{n}:=k^{3}(c_{0}-w_{0}^{2})\dfrac{k^{2}n^{4}+k^{2}n^{2}+3n^{2}-1}{(1+k^{2}n^{2})^{2}},
		\end{equation}
		\begin{equation}
			\dot{\mathcal A}_{0,0}
			\begin{pmatrix}
				f_{1}^{+}\\
				f_{1}^{-}
			\end{pmatrix}
			=
			ki\frac{2k^{2}}{k^{2}+1}(c_{0}-w_{0}^{2})
			\begin{pmatrix}
				\cos z\\
				\sin z
			\end{pmatrix},
			\quad \dot{\mathcal A}_{0,0}f_{0}^{+}=-ik^{3}(c_{0}-w_{0}^{2})f_{0}^{+},
		\end{equation}
		\begin{equation}
			\mathcal A'_{0,0}
			\begin{pmatrix}
				f_{1}^{+}\\
				f_{1}^{-}
			\end{pmatrix}
			=
			k\frac{12+6k^{2}}{1+4k^{2}}w_{0}
			\begin{pmatrix}
				\sin(2z)\\
				-\cos(2z)
			\end{pmatrix},
			\quad \mathcal A'_{0,0}f_{0}^{+}=k\frac{12+2k^{2}}{1+k^{2}}w_{0}\sin zf_{0}^{+},
		\end{equation}
		\begin{equation}
			\begin{aligned}
				&\dot{\mathcal A}'_{0,0}
				\begin{pmatrix}
					f_{1}^{+}\\
					f_{1}^{-}
				\end{pmatrix}
				=
				kiw_{0}\left[
				\frac{-12k^{4}+15k^{2}-6}{(1+4k^{2})^{2}}
				\begin{pmatrix}
					\cos(2z)\\
					\sin(2z)
				\end{pmatrix}
				-
				\begin{pmatrix}
					6+k^{2}\\
					0
				\end{pmatrix}
				\right],\\
				&\dot{\mathcal A}'_{0,0}f_{0}^{+}=kiw_{0}\frac{8k^{2}-12}{(1+k^{2})^{2}}\cos zf_{0}^{+}.
			\end{aligned}
		\end{equation}
	\end{lemma}
	
	Now, we are prepared to compute $\dot P_{0,0}f_{m}^{\sigma}$ and $P'_{0,0}f_{m}^{\sigma}$.
	\begin{lemma}\label{lem:dotP00fm}
		One has
		\begin{equation}
			\dot P_{0,0}
			\begin{pmatrix}
				f_{1}^{+}\\
				f_{1}^{-}
			\end{pmatrix}
			=
			\begin{pmatrix}
				0\\
				0
			\end{pmatrix},
			\quad
			\dot P_{0,0}f_{0}^{+}=0,
		\end{equation}
		\begin{equation}
			P'_{0,0}
			\begin{pmatrix}
				f_{1}^{+}\\
				f_{1}^{-}
			\end{pmatrix}
			=w_{0}(k^{2}(c_{0}-w_{0}^{2}))^{-1}(2+k^{2})
			\begin{pmatrix}
				\cos(2z)\\
				\sin(2z)
			\end{pmatrix},
			\quad
			P'_{0,0}f_{0}^{+}=0.
		\end{equation}
	\end{lemma}
	
	\begin{proof}
		Using the residue theorem and Lemma \ref{lem:U.taylor.exp}--\ref{lem:formulas}, we obtain
		\begin{equation}
			\begin{aligned}
				\dot P_{0,0}f_{1}^{+}&=-\frac{1}{2\pi i}\oint_{\Gamma}(\mathcal A_{0,0}-\lambda)^{-1}\frac{1}{\lambda}\dot{\mathcal A}_{0,0}f_{1}^{+}\,d\lambda\\
				&=-\frac{1}{2\pi i}\oint_{\Gamma}(\mathcal A_{0,0}-\lambda)^{-1}\frac{1}{\lambda}k\left(i\frac{2k^{2}}{k^{2}+1}(c_{0}-w_{0}^{2})\right)\cos z\,d\lambda\\
				&=\frac{1}{2\pi i}k\left(i\frac{2k^{2}}{k^{2}+1}(c_{0}-w_{0}^{2})\right)\oint_{\Gamma}\frac{1}{\lambda^{2}}\cos z\,d\lambda\\
				&=0,
			\end{aligned}
		\end{equation}
		and
		\begin{equation}
			\begin{aligned}
				P'_{0,0}f_{1}^{+}&=-\frac{1}{2\pi i}\oint_{\Gamma}(\mathcal A_{0,0}-\lambda)^{-1}\frac{1}{\lambda}\mathcal A'_{0,0}f_{1}^{+}\,d\lambda\\
				&=-\frac{1}{2\pi i}\oint_{\Gamma}(\mathcal A_{0,0}-\lambda)^{-1}\frac{1}{\lambda}k\left(\frac{12+6k^{2}}{1+4k^{2}}w_{0}\right)\sin(2z)\,d\lambda\\
				&=-\frac{1}{2\pi i}k\frac{12+6k^{2}}{1+4k^{2}}w_{0}\oint_{\Gamma}\frac{1}{\lambda}\frac{-a_{2}\cos(2z)-\lambda\sin(2z)}{a_{2}^{2}+\lambda^{2}}\,d\lambda\\
				&=k\frac{12+6k^{2}}{1+4k^{2}}w_{0}\frac{\cos(2z)}{a_{2}},
			\end{aligned}
		\end{equation}
		with $a_{2}=k^{3}(c_{0}-w_{0}^{2})\frac{6}{1+4k^{2}}$.
		
		The computations of $f_{1}^{-}$ and $f_{0}^{+}$ are similar.
	\end{proof}
	
	\begin{lemma}\label{lem:dotP'00fm}
		One has
		\begin{equation}
			\dot P'_{0,0}
			\begin{pmatrix}
				f_{1}^{+}\\
				f_{1}^{-}
			\end{pmatrix}
			=
			iw_{0}(k^{2}(c_{0}-w_{0}^{2}))^{-1}\frac{k^{4}-2}{k^{2}+1}
			\begin{pmatrix}
				\sin(2z)\\
				-\cos(2z)
			\end{pmatrix},
			\quad
			\dot P'_{0,0}f_{0}^{+}=0.
		\end{equation}
		Consequently, 
		\begin{equation}
			P_{0,0}\dot P'_{0,0}
			\begin{pmatrix}
				f_{1}^{+}\\
				f_{1}^{-}
			\end{pmatrix}
			=
			\begin{pmatrix}
				0\\
				0
			\end{pmatrix},
			\quad
			P_{0,0}\dot P'_{0,0}f_{0}^{+}=0.
		\end{equation}
	\end{lemma}
	
	\begin{proof}
		Writing $R_{\lambda}:=(\mathcal A_{0,0}-\lambda)^{-1}$, we decompose
		\begin{equation}
			\begin{aligned}
				\dot P'_{0,0}f_{1}^{+}=&-\frac{1}{2\pi i}\oint_{\Gamma}R_{\lambda}\dot{\mathcal A}_{0,0}R_{\lambda}\mathcal A'_{0,0}R_{\lambda}f_{1}^{+}\,d\lambda\\&-\frac{1}{2\pi i}\oint_{\Gamma}R_{\lambda}\mathcal A'_{0,0}R_{\lambda}\dot{\mathcal A}_{0,0}R_{\lambda}f_{1}^{+}\,d\lambda\\&+\frac{1}{2\pi i}\oint_{\Gamma}R_{\lambda}\dot{\mathcal A}'_{0,0}R_{\lambda}f_{1}^{+}\,d\lambda=:\mathrm{I}+\mathrm{II}+\mathrm{III}.
			\end{aligned}
		\end{equation}
		Using the residue theorem and Lemma \ref{lem:U.taylor.exp}--\ref{lem:formulas}, we obtain
		\begin{equation}
			\begin{aligned}
				\mathrm{I}=&\frac{1}{2\pi i}\oint_{\Gamma}R_{\lambda}\dot{\mathcal A}_{0,0}R_{\lambda}\frac{1}{\lambda}\mathcal A'_{0,0}f_{1}^{+}\,d\lambda\\
				=&\frac{1}{2\pi i}\oint_{\Gamma}R_{\lambda}\dot{\mathcal A}_{0,0}R_{\lambda}\frac{1}{\lambda}k\left((12+6k^{2})w_{0}\frac{1}{1+4k^{2}}\right)\sin(2z)\,d\lambda\\
				=&\frac{1}{2\pi i}k\left((12+6k^{2})w_{0}\frac{1}{1+4k^{2}}\right)\oint_{\Gamma}R_{\lambda}\dot{\mathcal A}_{0,0}\frac{1}{\lambda}\frac{-a_{2}\cos(2z)-\lambda\sin(2z)}{a_{2}^{2}+\lambda^{2}}\,d\lambda\\
				=&\frac{1}{2\pi i}k\left((12+6k^{2})w_{0}\frac{1}{1+4k^{2}}\right)\oint_{\Gamma}R_{\lambda}\frac{1}{\lambda}\left(\frac{-a_{2}}{a_{2}^{2}+\lambda^{2}}\dot{\mathcal A}_{0,0}\cos(2z)+\frac{-\lambda}{a_{2}^{2}+\lambda^{2}}\dot{\mathcal A}_{0,0}\sin(2z)\right)\,d\lambda\\
				=&\frac{1}{2\pi i}k\left((12+6k^{2})w_{0}\frac{1}{1+4k^{2}}\right)\oint_{\Gamma}R_{\lambda}\frac{1}{\lambda}\left(\frac{-a_{2}}{a_{2}^{2}+\lambda^{2}}ib_{2}\cos(2z)+\frac{-\lambda}{a_{2}^{2}+\lambda^{2}}ib_{2}\sin(2z)\right)\,d\lambda\\
				=&\frac{1}{2\pi i}k\left((12+6k^{2})w_{0}\frac{1}{1+4k^{2}}\right)\oint_{\Gamma}\left(\frac{-a_{2}}{\lambda(a_{2}^{2}+\lambda^{2})}ib_{2}\frac{-\lambda\cos(2z)+a_{2}\sin(2z)}{a_{2}^{2}+\lambda^{2}}\right.\\&\left.\qquad\qquad\qquad\qquad\qquad\qquad\qquad+\frac{-\lambda}{\lambda(a_{2}^{2}+\lambda^{2})}ib_{2}\frac{-a_{2}\cos(2z)-\lambda\sin(2z)}{a_{2}^{2}+\lambda^{2}}\right)\,d\lambda\\
				=&k\left(i(12+6k^{2})w_{0}\frac{1}{1+4k^{2}}b_{2}\right)\frac{-\sin(2z)}{a_{2}^{2}},
			\end{aligned}
		\end{equation}
		\begin{equation}
			\begin{aligned}
				\mathrm{II}=&\frac{1}{2\pi i}\oint_{\Gamma}R_{\lambda}\mathcal A'_{0,0}R_{\lambda}\frac{1}{\lambda}\dot{\mathcal A}_{0,0}f_{1}^{+}\,d\lambda\\
				=&\frac{1}{2\pi i}\oint_{\Gamma}R_{\lambda}\mathcal A'_{0,0}R_{\lambda}\frac{1}{\lambda}k\left(i\frac{2k^{2}}{k^{2}+1}(c_{0}-w_{0}^{2})\right)f_{1}^{+}\,d\lambda\\
				=&-\frac{1}{2\pi i}k\left(i\frac{2k^{2}}{k^{2}+1}(c_{0}-w_{0}^{2})\right)\oint_{\Gamma}R_{\lambda}\mathcal A'_{0,0}\frac{1}{\lambda^{2}}f_{1}^{+}\,d\lambda\\
				=&-\frac{1}{2\pi i}k\left(i\frac{2k^{2}}{k^{2}+1}(c_{0}-w_{0}^{2})\right)\oint_{\Gamma}R_{\lambda}\frac{1}{\lambda^{2}}k\left((12+6k^{2})w_{0}\frac{1}{1+4k^{2}}\right)\sin(2z)\,d\lambda\\
				=&-\frac{1}{2\pi i}k\left(i\frac{2k^{2}}{k^{2}+1}(c_{0}-w_{0}^{2})\right)k\left((12+6k^{2})w_{0}\frac{1}{1+4k^{2}}\right)\oint_{\Gamma}\frac{1}{\lambda^{2}}\frac{-a_{2}\cos(2z)-\lambda\sin(2z)}{a_{2}^{2}+\lambda^{2}}\,d\lambda\\
				=&k\left(i\frac{2k^{2}}{k^{2}+1}(c_{0}-w_{0}^{2})\right)k\left((12+6k^{2})w_{0}\frac{1}{1+4k^{2}}\right)\frac{\sin(2z)}{a_{2}^{2}},
			\end{aligned}
		\end{equation}
		and
		\begin{equation}
			\begin{aligned}
				\mathrm{III}&=\frac{1}{2\pi i}\oint_{\Gamma}R_{\lambda}\dot{\mathcal A}'_{0,0}R_{\lambda}f_{1}^{+}\,d\lambda\\
				&=-\frac{1}{2\pi i}\oint_{\Gamma}R_{\lambda}\frac{1}{\lambda}\dot{\mathcal A}'_{0,0}f_{1}^{+}\,d\lambda\\
				&=-\frac{1}{2\pi i}\oint_{\Gamma}\frac{1}{\lambda}R_{\lambda}k\left(iw_{0}\left(\frac{-12k^{4}+15k^{2}-6}{(1+4k^{2})^{2}}\cos(2z)-(6+k^{2})\right)\right)\,d\lambda\\
				&=-\frac{1}{2\pi i}kiw_{0}\oint_{\Gamma}\frac{1}{\lambda}\left(\frac{-12k^{4}+15k^{2}-6}{(1+4k^{2})^{2}}\frac{-\lambda\cos(2z)+a_{2}\sin(2z)}{a_{2}^{2}+\lambda^{2}}+(6+k^{2})\frac{1}{\lambda}\right)\,d\lambda\\
				&=k\left(-iw_{0}\frac{-12k^{4}+15k^{2}-6}{(1+4k^{2})^{2}}\right)\frac{\sin(2z)}{a_{2}},
			\end{aligned}
		\end{equation}
		with $a_{2}=k^{3}(c_{0}-w_{0}^{2})\frac{6}{1+4k^{2}}$ and $b_{2}=k^{3}(c_{0}-w_{0}^{2})\frac{20k^{2}+11}{(1+4k^{2})^{2}}$.
		Therefore,
		\begin{equation}
			\dot P'_{0,0}f_{1}^{+}=iw_{0}(k^{2}(c_{0}-w_{0}^{2}))^{-1}\frac{k^{4}-2}{k^{2}+1}\sin(2z),
		\end{equation}
		and
		\begin{equation}
			P_{0,0}\dot P'_{0,0}f_{1}^{+}=0,
		\end{equation}
		using
		\begin{equation}
			\begin{aligned}
				P_{0,0}\sin(2z)&=-\frac{1}{2\pi i}\oint_{\Gamma}(\mathcal A_{0,0}-\lambda)^{-1}\sin(2z)\,d\lambda\\
				&=-\frac{1}{2\pi i}\oint_{\Gamma}\frac{-a_{2}\cos(2z)-\lambda\sin(2z)}{a_{2}^{2}+\lambda^{2}}\,d\lambda\\
				&=0.
			\end{aligned}
		\end{equation}
		
		The computations of $f_{1}^{-}$ and $f_{0}^{+}$ are similar.
	\end{proof}
	
	To obtain the refined expansions stated in Lemma \ref{lem:expansion.basis}, the following lemma shows that the basis vectors are independent of $\xi$ when $a=0$. The proof follows by the same argument as in \cite[Lemma B.2]{FGL2026} and is therefore omitted.
	
	\begin{lemma}
		For every $\xi$ small enough, one has $P_{\xi,0} P_{0,0}=P_{0,0}$ and $U_{\xi,0} P_{0,0}=P_{0,0}$. In particular $f_{m}^{\sigma}(\xi,0)=f_{m}^{\sigma}$ for $(m,\sigma) \in\{(1,+),(1,-),(0,+)\}$.
	\end{lemma}
	
	\begin{proof}[Proof of Lemma \ref{lem:expansion.basis}]
		The preceding lemma gives $f_{m}^{\sigma}(\xi,0)=f_{m}^{\sigma}$, so no terms depending only on $\xi$ occur in the expansions of the basis vectors. Combining the preceding calculations with the parity properties in \eqref{parity.property.basis} and the reality of $U_{0,a}$, we obtain the following expansions, where $even_{0}$ and $even_{1}$ are real-valued even functions and $odd_{0}$ is a real-valued odd function:
		\begin{equation}
			\begin{aligned}
				f_{1}^{+}(\xi,a)={}&U_{\xi,a}f_{1}^{+}\\
				={}&\cos z+2a\frac{(k^{2}+2)(k^{2}+1)}{10k^{2}w_{0}}\cos(2z)\\&-2i\xi a\frac{2-k^{4}}{10k^{2}w_{0}}\sin(2z)+a^{2}even_{0}(z)+\mathcal O(\xi^{2}a,\xi a^{2},a^{3}),\\
				f_{1}^{-}(\xi,a)={}&U_{\xi,a}f_{1}^{-}\\
				={}&\sin z+2a\frac{(k^{2}+2)(k^{2}+1)}{10k^{2}w_{0}}\sin(2z)\\&+2i\xi a\frac{2-k^{4}}{10k^{2}w_{0}}\cos(2z)+a^{2}odd_{0}(z)+\mathcal O(\xi^{2}a,\xi a^{2},a^{3}),\\
				f_{0}^{+}(\xi,a)={}&U_{\xi,a}f_{0}^{+}={}\frac{1}{\sqrt{2}}+a^{2}even_{1}(z)+\mathcal O(\xi^{2}a,\xi a^{2},a^{3}).
			\end{aligned}
		\end{equation}
		The zero average properties of coefficients $even_{0}(z)$ and $odd_{0}(z)$ follow from \eqref{f1+.zero.ave} and \eqref{f1-.zero.ave}. To determine $even_{1}(z)$, set $\xi=0$. Since $\phi_{3}\in\mathcal V_{0,a}=\operatorname{Ran}P_{0,a}$ and $P_{0,a}$ is a projection, we have $P_{0,a}\phi_{3}=\phi_{3}$. Using $P_{0,a}=P_{0,0}+\mathcal O(a)$ and the expansion of $\phi_{3}$ in \eqref{e:coper_{b}asis}, we obtain
		\[
		\begin{aligned}
			P_{0,a}\frac{1}{\sqrt{2}}-\frac{1}{\sqrt{2}}
			&=(\mathrm{Id}-P_{0,a})\left(\phi_{3}-\frac{1}{\sqrt{2}}\right)\\
			&=-\frac{a^{2}}{\sqrt{2}w_{0}}(\mathrm{Id}-P_{0,0})(p_{1}+p_{2}\cos(2z))+\mathcal O(a^{3})\\
			&=-\frac{a^{2}p_{2}}{\sqrt{2}w_{0}}\cos(2z)+\mathcal O(a^{3}),
		\end{aligned}
		\]
		where the last equality follows from $P_{0,0}1=1$ and $P_{0,0}\cos(2z)=0$. In particular, $(P_{0,a}-P_{0,0})\frac{1}{\sqrt{2}}=\mathcal O(a^{2})$. Since $P_{0,a}-P_{0,0}=\mathcal O(a)$, it follows that $(P_{0,a}-P_{0,0})^{2}P_{0,a}\frac{1}{\sqrt{2}}=\mathcal O(a^{3})$. Expanding the inverse square root in \eqref{def.U}, we therefore obtain
		\[
		\begin{aligned}
			f_{0}^{+}(0,a)=&U_{0,a}\frac{1}{\sqrt{2}}\\
			=&\left(\mathrm{Id}-(P_{0,a}-P_{0,0})^{2}\right)^{-1/2}P_{0,a}\frac{1}{\sqrt{2}}\\
			=&P_{0,a}\frac{1}{\sqrt{2}}+\frac{1}{2}(P_{0,a}-P_{0,0})^{2}P_{0,a}\frac{1}{\sqrt{2}}+\mathcal O(a^{4})\\
			=&P_{0,a}\frac{1}{\sqrt{2}}+\mathcal O(a^{3})\\
			=&\frac{1}{\sqrt{2}}-\frac{a^{2}p_{2}}{\sqrt{2}w_{0}}\cos(2z)+\mathcal O(a^{3}).
		\end{aligned}
		\]
		Comparing the coefficients of $a^{2}$ yields $even_{1}(z)=-\frac{p_{2}}{\sqrt{2}w_{0}}\cos(2z)$.
		Finally, differentiating the analytic expansions with respect to $\xi$ at $\xi=0$ yields
		\[
		\begin{aligned}
			\partial_{\xi}f_{1}^{+}(0,a)&=-2ia\frac{2-k^{4}}{10k^{2}w_{0}}\sin(2z)+\mathcal O(a^{2}),\\
			\partial_{\xi}f_{1}^{-}(0,a)&=2ia\frac{2-k^{4}}{10k^{2}w_{0}}\cos(2z)+\mathcal O(a^{2}),\\
			\partial_{\xi}f_{0}^{+}(0,a)&=\mathcal O(a^{2}), \quad \partial_{\xi}^{2}f_{m}^{\sigma}(0,a)=\mathcal O(a).
		\end{aligned}
		\]
		This completes the proof.
	\end{proof}

	\vspace{0.5\baselineskip}
	
	\noindent{\bf Acknowledgements} \, This work is supported by the special foundation for Guangxi Ba Gui Scholars and Junwu Scholars of Guangxi University, and the National Natural Science Foundation of China (Grant Nos. 12571172 and 12475049).
	
	\noindent{\bf Disclosure on AI Use} \, All mathematical proofs and calculations in this manuscript were carried out independently of AI. AI tools were used to improve the language. The authors take full responsibility for all mathematical arguments.
	
	\noindent{\bf Conflict of interest} \, The authors declare that they have no conflict of interest.

	\end{document}